\documentclass[11pt,a4paper]{article}

\usepackage[margin=2.5cm]{geometry}
\usepackage{amsmath,amssymb,amsthm,mathtools}
\usepackage[T1]{fontenc}
\usepackage{lmodern}
\usepackage{microtype}
\usepackage{enumitem}
\usepackage[bookmarks=false,colorlinks=true,linkcolor=blue,citecolor=blue,urlcolor=blue]{hyperref}

\theoremstyle{plain}
\newtheorem{theorem}{Theorem}[section]
\newtheorem{proposition}[theorem]{Proposition}
\newtheorem{lemma}[theorem]{Lemma}
\newtheorem{corollary}[theorem]{Corollary}
\theoremstyle{definition}
\newtheorem{definition}[theorem]{Definition}
\newtheorem{example}[theorem]{Example}
\theoremstyle{remark}
\newtheorem{remark}[theorem]{Remark}

\def \e{\eqref }

\title{\textbf{Geometric inequalities for statistical submanifolds: A survey}}

\author{Bang-Yen Chen$^{1}$ and Aliya Naaz Siddiqui$^{2*}$\\
\small $^{1}$Department of Mathematics, Michigan State University,\\
\small 619 Red Cedar Road, East Lansing, Michigan 48824, USA\\
\small E-mail: \  \texttt{chenb@msu.edu}\\
\small $^{2*}$Department of Mathematics \& Statistics, School of Basic Sciences, \\
\small Galgotias University, Greater Noida 203201, Uttar Pradesh, India\\
\small E-mail: \ \texttt{aliya.siddiqui@galgotiasuniveristy.edu.in}}

\begin{document}
\maketitle

\begin{abstract}
Statistical manifolds are mathematical spaces in which each point represents a probability distribution. Such manifolds play a central role in information geometry. In the 1980s,  S. Amari significantly advanced the modern theory of statistical manifolds and information geometry by introducing the notions of dual connections and dually flat structures. Today, information geometry and statistical manifolds are expanding into many fields, including mathematics, physics, economics, and the life sciences.
 In this century, statistical submanifolds of statistical manifolds have been intensively studied, and many geometric inequalities for statistical submanifolds have been established. The main aim of this paper is to present a comprehensive survey of geometric inequalities for statistical submanifolds established during this century.
\end{abstract}

\tableofcontents
\bigskip

\section{Introduction}\label{S1}

Curvature invariants constitute central objects in Riemannian geometry, as they capture essential intrinsic features of Riemannian manifolds and strongly influence their global and local geometric properties. These quantities provide a natural framework for describing and comparing geometric structures. Beyond pure mathematics, curvature invariants also play a significant role in physical theories. In classical mechanics, the force necessary to maintain uniform motion along a curve is proportional to the curvature of the path. In the context of general relativity, the evolution of matter and light in a gravitational field is governed by the curvature of spacetime. Furthermore, many natural and biological forms, including soap films and cellular membranes, are shaped by curvature-driven phenomena.

From a classical viewpoint, the most intensively investigated curvature invariants are sectional curvature, scalar curvature, and Ricci curvature. One of the most fundamental problems in differential geometry for submanifolds is to find optimal inequalities relating intrinsic curvature invariants and extrinsic invariants for submanifolds, in particular, in space forms (see \cite{c96,c99,c02}). For over a century, the fundamental relationship between the intrinsic curvature of a submanifold
and its extrinsic curvature was governed primarily by the Gauss equation. However, a major limitation persisted; namely, classical inequalities did not provide sharp bounds when dealing with arbitrary
codimensions.

In \cite{c96}, the first author established a generalized Euler inequality for submanifolds in real space forms. Also, he discovered a sharp relationship between the Ricci curvature and the squared mean curvature for submanifolds of a real space form, known today as the Chen-Ricci inequality  \cite{c96,c99,CB24}. Furthermore, he introduced the $\delta$-invariants (known today as Chen invariants) for Riemannian manifolds. Additionally, he established optimal inequalities for arbitrary submanifolds in a Riemannian manifold that involve his new invariants and the squared mean curvature of the submanifolds (see e.g., \cite{c93,c98,c00,c05,book11,CV23}).

A statistical manifold is a type of mathematical space where each point represents a probability distribution. These manifolds are a central concept in information geometry. The term "statistical manifold" itself was first introduced by Shun-ichi Amari in 1985 (see \cite{Amari85}). This concept originated in the mid-20th century through the work of several mathematicians. In 1945, C. R. Rao provided the foundational idea via the Fisher information matrix to define a Riemannian metric on a space of probability distributions (cf. \cite{Cen82}).  Sergey Chentsov developed in the 1970s the theory of statistical manifolds in a geometric context, introducing linear connections (see \cite{Cen82}).
In the 1980s, S. Amari significantly advanced the modern theory of statistical manifolds and information geometry. In particular, he introduced the notion of dual connections and the dually flat structure, which are central to the field. Since then, information geometry has made remarkable progress and has become one of the basic methods in many fields dealing with probability and information. Today, information geometry is expanding into many fields, such as mathematics, physics, economics, and life sciences.

In this century, statistical submanifolds of statistical manifolds have been intensively studied. Many geometric inequalities for statistical submanifolds have been established. The main aim of this paper is to present a comprehensive survey of geometric inequalities for statistical submanifolds.

\section{Prelimaries}\label{S2}

For the general references on Riemannian manifolds and submanifolds, we refer to   \cite{book73,book11,book17}.

\subsection{Chen invariants}\label{S2.1}

Assume $M$ is a Riemannian $n$-manifold. We denote by ${\mathfrak X}(M)$  the space consisting of smooth vector fields on $M$. Consider a local orthonormal frame
$e_1,\ldots,e_n$ in $M$. Denote by $K(e_i\wedge e_j)$  the sectional curvatures of $M$ of the plane section spanned by $e_i$ and $e_j$ at a point $p\in M$. Then the {\it scalar curvature} $\tau$ of $M$ at $p$ is defined by
$$\tau(p)=\sum_{1\leq i<j\leq n} K(e_i\wedge e_j).$$
Analogously, for  a linear $k$-subspace $\mathcal P$ of $T_{p}M$, one may define scalar curvature $\rho(\mathcal P)$ of $\mathcal P$.

For  a positive integer $n \geq 3$ and $k$ a positive integer satisfying $k\leq \frac{n}{2}$, let $\mathcal S(n,k)$ be the set  consisting of $k$-tuples $(n_1,\ldots,n_k)$ of integers $\geq 2$ satisfying  $n_1< n\;\; and \;\; n_1+\cdots+n_k\leq n.$

At a point $p\in M$, the first author defined the following {\it $\delta$-invariants}:
\begin{align}\label{2.1.1}&\delta{(n_1,\ldots,n_k)}(p)=\tau(x)-\inf\{\tau(\mathcal P_1)+\cdots+ \tau(\mathcal P_k)\},\end{align}
where $\mathcal P_1,\ldots,\mathcal P_k$ run over all $k$ mutually orthogonal subspaces of $T_pM$ with $\dim \mathcal P_j=n_j$  (see, e.g., \cite{c93,c98,c00}).
In particular, we have
\begin{enumerate}
\item $\delta{(2)}=\tau-\inf K$, where $K$ is the sectional curvature, and
\item $\delta(n-1)=\max Ric$,
where $Ric$ is the Ricci curvature of $M$.
\item $\delta(\emptyset)=\tau$ for $n\geq 2$ and $k=0$.
\end{enumerate}

\subsection{Basics on Riemannian manifolds and submanifolds}\label{S2.2}

Let $M$ be a Riemannian $n$-manifold $M$ isometrically immersed in a Riemannian $m$-manifold $\widetilde M^m$.  Denote by $\nabla$ and ${\widetilde
\nabla}$ the Levi-Civita connections of $M$ and
$\widetilde M^m$, respectively. Then the Gauss and Weingarten
formulas are then given respectively by
\begin{align*} &{\widetilde \nabla}_{X}Y=\nabla_{X} Y +h(X,Y),
\quad {\widetilde\nabla}_{X}\xi =-A_{\xi}X+D_{X}\xi \end{align*}
for tangent vector fields $X,Y$ and  $\xi$ a normal vector field of $M$, where $h$ is the second fundamental form, $A$ the shape operator, and $D$ the normal connection of the submanifold.
The mean curvature vector $\overrightarrow{H}$ is given by
$\overrightarrow{H} = {1\over n}\,\hbox{\rm trace}\, h. $
 The {\it squared mean curvature} is defined by
$H^2=\left<\right.\hskip-.02in \overrightarrow{H},\overrightarrow{H}\hskip-.02in
\left.\right>.$

A submanifold is called {\it minimal} (resp., {\it totally geodesic}) if its mean curvature vector (resp., its second fundamental form) vanishes identically.

\subsection{Universal inequalities involving $\delta$-invariants}\label{S2.3}

 \noindent For each $(n_1,\ldots,n_k)\in \mathcal S(n,k)$, we put (cf. \cite{c93,c98,c00})
\begin{align}\label{2.2.1}& a(n_1,\ldots,n_k)={1\over2} {{n(n-1)}}-{1\over2}\sum_{j=1}^k {{n_j(n_j-1)}},\quad
 \\&\label{2.2.2} b(n_1,\ldots,n_k)= {{n^2(n+k-1-\sum_j n_j)}\over{2(n+k-\sum_j n_j)}}.\end{align}
  The first author proved the following optimal inequalities (see \cite{c05,book11}).

\begin{theorem} \label{T:2.2.1}  Let $f:M\to \widetilde M^{m}$ be an isometric immersion of a Riemannian $n$-manifold into a  Riemannian $m$-manifold. Then, for each  $p\in M$ and each $k$-tuple $(n_1,\ldots,n_k)\in \mathcal S(n,k)$,  we have
\begin{align}\label{2.2.3}\delta{(n_1,\ldots,n_k)}(p) \leq  b(n_1,\ldots,n_k)H^2(p)+a(n_1,\ldots,n_k)\max\tilde K(p),\end{align}  where $\max\widetilde K(p)$ denotes the maximum of the sectional curvature function of $\widetilde M^m$ restricted to $2$-plane sections of the tangent space $T_pM$ of $M$ at $p$.
\end{theorem}

An important special case of Theorem \ref{T:2.2.1} is the following.

 \begin{theorem} \label{T:2.2.2} {\rm \cite{c98,c00}}
For an isometric immersion $f:M\to R^m(c)$ from a Riemannian $n$-manifold $M$ into a real space form $R^m(c)$ of constant curvature $c$ and for an  $k$-tuple $(n_1,\ldots,n_k)\in \mathcal S(n,k)$, we have
\begin{align}\label{2.2.4} \delta(n_1,\ldots,n_k)\leq b(n_1,\ldots, n_k)H^2+a(n_1,\ldots,n_k)c,\end{align}
where $H^2$ is the squared mean curvature of $M$ in $R^m(c)$.
\end{theorem}

Theorems \ref{T:2.2.1} and \ref{T:2.2.2} have many applications (see \cite{book11} and the references therein).
 For $k=0$, they imply the following generalized Euler inequality \cite{c96}.

\begin{corollary}\label{C:2.2.1}  Let $M$  be a submanifold of a  a real space form $R^m(c)$. Then $\rho \leq H^{2}+c$, where $\rho=2 \tau/n(n-1)$ is the normalized scalar curvature.
\end{corollary}

Since $\delta(n-1)={\rm max} \, {Ric}$,  Theorem \ref{T:2.2.2} implies the following.

\begin{corollary} \label{C:2.2.3}  \cite{c99} Let $M$ be a submanifold  of a real space form $R^m(c)$  of constant sectional curvature $c$. If $\dim M=n\geq 3$, then
\begin{align}\label{2.2.6} {Ric}(X)\leq \frac{n^{2}H^{2}}{4} +(n-1)c.
\end{align}
\end{corollary}

\begin{corollary} \label{C:2.2.4}  \cite{c93} Let $M$ be a submanifold  of a real space form $R^m(c)$. If $n\geq 3$, then
\begin{align}\label{2.2.7} \delta(2) \leq  \frac{n^2(n-2)}{2(n-1)}H^2 +
\tfrac12(n+1)(n-2) c.\end{align}
\end{corollary}

\begin{remark} Inequalities \eqref{2.2.6} and \eqref{2.2.7} are known as the Chen-Ricci inequality and the first Chen inequality, respectively.
\end{remark}

\section{Statistical manifolds and submanifolds}\label{S3}

\subsection{Statistical manifolds}\label{S3.1}

Let $(\widetilde{M}, \tilde{g})$ be a Riemannian manifold endowed with a pair of torsion-free affine connections $\widetilde{\nabla}$ and $\widetilde{\nabla}^*$. We call $(\widetilde{\nabla}, \tilde{g})$ a {\it statistical structure} on $\widetilde{M}$ if it satisfies the following Codazzi equation:
\begin{eqnarray*}
	(\widetilde{\nabla}_{X}\tilde{g})(Y,Z) = (\widetilde{\nabla}_{Y}\tilde{g})(X,Z), \quad \forall X,Y,Z \in \mathfrak{X}(\widetilde M).
\end{eqnarray*}
  By definition, a {\it statistical manifold} is a Riemannian manifold $(\widetilde{M}, \tilde{g})$ equipped with a statistical structure $(\widetilde{\nabla}, \tilde{g})$ such that
\begin{eqnarray*}
	X\tilde{g}(Y,Z) = \tilde{g}(\widetilde{\nabla}_{X}Y ,Z) +  \tilde{g}(Y , \widetilde{\nabla}^*_{X}Z).
\end{eqnarray*}
We denote the statistical manifold simply by $(\widetilde{M}, \widetilde{\nabla},\tilde{g})$.

It is well-known that every torsion-free connection, $\widetilde{\nabla}$, on a Riemannian manifold $(\widetilde{M}, \tilde{g})$ admits a dual connection $\widetilde{\nabla}^*$ such that
\begin{eqnarray*}
	\widetilde{\nabla}^\circ = \frac{\widetilde{\nabla} + \widetilde{\nabla}^*}{2},
\end{eqnarray*}
where $\widetilde{\nabla}^\circ$ is the Levi-Civita connection on $(\widetilde{M}, \tilde{g})$.

Let $\widetilde{R}$ and  $\widetilde{R}^*$ denote the curvature tensors of the dual connections $\widetilde{\nabla}$ and $\widetilde{\nabla}^*$, respectively. We denote the curvature tensor of the Levi-Civita connection $\widetilde{\nabla}^\circ$ by $\hat{R}^\circ$, which is called the Riemannian curvature tensor of $(\widetilde{M}, \tilde{g})$.

A statistical structure $(\widetilde{\nabla}, \tilde{g})$ on a Riemannian manifold $(\widetilde{M}, \tilde{g})$ is said to be of constant curvature $c$  if we have
\begin{eqnarray*}
	\widetilde{R}(X,Y) =c\{ \tilde{g}(Y,Z)X-  \tilde{g}(X,Z)Y\}
\end{eqnarray*}
for a real number $c$. A statistical structure $(\widetilde{\nabla}, \tilde{g})$ of constant curvature $0$ is called a {\it Hessian structure}.

It is known that the curvature tensors $\widetilde{R}$ and  $\widetilde{R}^*$ of the dual connections satisfy (see  \cite{NS94})
\begin{equation}\label{3.1,1}
	\tilde{g}(\widetilde{R}(X,Y)Z,W)  = -\tilde{g}(\widetilde{R}^*(X,Y)W,Z).
\end{equation}
It follows from \e{3.1,1} that if $(\widetilde \nabla,\tilde g)$ is a statistical structure of constant structure $c$, then the dual connection $({\widetilde \nabla}^{*},{\tilde g)}^{*}$  also a statistical structure of constant $c$.

Because the dual connections are not metric in general, one cannot define the sectional curvature as in Riemannian geometry; therefore, B. Opozda \cite{Opozda16} defined the sectional curvature of a plane section $\pi \subset T\widetilde{M}$ with orthonormal basis  $\{X,Y\}$ in a statistical manifold $\widetilde{M}$ as
\begin{equation}\label{3.1.2}
	\widetilde{K}(\pi) = \frac{1}{2}\big[\tilde{g}(\widetilde{R}(X,Y)Y,X)  + \tilde{g}(\widetilde{R}^*(X,Y)Y,X)\big].
\end{equation}

\subsection{Statistical submanifolds}\label{S3.2}

Let $M$ be a submanifold of an $m$-dimensional statistical manifold $(\widetilde M,\widetilde \nabla, \tilde g)$, and let $g$ be the induced metric on $M$.
The affine connection $\nabla$ on $M$ is defined by
 $$\nabla_{X}Y=(\widetilde \nabla_{X}Y)^{T},$$
 where $(\;\,)^{T}$  is the orthogonal projection of the tangent space of $M$ with respect to $\tilde g$. Then $(M,\nabla,g)$ becomes a statistical manifold.

Denote by $T^{\perp}M$ the normal bundle of $M$ in $\widetilde M$ with respect to $\tilde g$.
Then the second fundamental form of $M$ for $\widetilde \nabla$ by
$$h(X,Y)=(\widetilde \nabla_{X}Y)^{\perp}$$ on $T^{\perp}M$ with respect to  $\tilde g$.
Analogously, one can define $h^{*}(X,Y)$ and ${h}^{\circ}(X,Y)$ with respect to the conjugate connection $\nabla^{*}$ and the Levi-Civita connection $\widetilde \nabla^{\circ}$, respectively.

Let $\{e_1, \cdots, e_{n}\}$ and $\{xi_1, \cdots \xi_{m}\}$ be orthonormal tangent and normal frames of the tangent bundle and normal bundle of $M$ at a point $p \in M$, respectively. Define  $$h^{r}_{ij} = g(h(e_{i}, e_{j}), \xi_{r}),  \quad h^{*r}_{ij} = g(h^{*}(e_i, e_j), \xi_r), \quad 1 \leq i, j \leq n;\, 1 \leq r \leq m. $$  The mean curvature vector fields of $M$ in $\widetilde M$ with respect to $\widetilde{\nabla}^\circ, \widetilde{\nabla}$, and $\widetilde{\nabla}^{*}$ are defined respectively by
\begin{align*} & H^{\circ}= \frac{1}{n} {\rm trace}_{g}{h}^{\circ}=\frac{1}{n}\sum^{m}_{r=1}\sum^{n}_{i=1}h^{\circ r}_{ii}\xi_{r}, \;\; \; \; H=\frac{1}{n} {\rm trace}_{g}h=\frac{1}{n}\sum^{m}_{r=1}\sum^{n}_{i=1}h^{r}_{ii}\xi_{r},
\end{align*}
\begin{align*}
    H^{*}=\frac{1}{n} {\rm trace}_{g}h^{*}=\frac{1}{n}\sum^{m}_{r=1}\sum^{n}_{i=1}h^{*r}_{ii}\xi_{r},
\end{align*}where $n=\dim M$.

 A statistical submanifold is said to be {\it doubly minimal} if $H=H^{*}=0$, and {
doubly totally-geodesic} if $h=h^{*}=0$. Moreover, a statistical submanifold is called {\it doubly totally-umbilical} if $h=g\otimes H$ and $h^{*}=g\otimes H^{*}$.

Since $h$ and $h^{*}$ are bilinear, there exist linear transformations $A_{\xi }$ and $A_{\xi }^{* }$ on $TM$ defined by
\begin{align}\label{3.2.1}&g(A_{\xi }X,Y) =g( h( X,Y) ,\xi),
\;\;  g( A_{\xi }^{* }X,Y) =g( h^{* }(X,Y) ,\xi), \end{align}
for any $\xi \in {\mathfrak X}( T^\perp M) $ and $X,Y\in {\mathfrak X}(M)$. The Weingarten
formulas are given by (see \cite{Vos89})
\begin{align}\label{3.2.2}& \tilde{\nabla}_{X}\xi =-A_{\xi }^{* }X+\nabla _{X}^{\perp }\xi ,
\;\; \tilde{\nabla}_{X}^{* }\xi =-A_{\xi }X+\nabla _{X}^{* \perp }\xi,\end{align}
for $X\in {\mathfrak X}(M)$ and $\xi \in {\mathfrak X}( T^\perp M) $, where $\nabla _{X}^{\perp }$ and $\nabla_{X}^{* \perp }$ are Riemannian dual connections with respect to the induced metric on $T^\perp M.$

For statistical submanifolds, the equations of Gauss, Codazzi, and Ricci were derived in \cite{Vos89}:
\begin{eqnarray}
\tilde{g}(\widetilde{R}(X,Y)Z,W)&=& g(R(X,Y)Z,W) +  \tilde{g}(h (X,Z) ,h^{*} (Y,W)) - \tilde g (h^{*} (X,W) , h (Y,Z)) ,\\
\tilde{g}(\widetilde{R}^{*}(X,Y)Z,W)&=& g(R(X,Y)Z,W) +  \tilde{g}(h^{*} (X,Z) ,h (Y,W)) - \tilde g (h (X,W) , h^{*} (Y,Z)),
\end{eqnarray}
\begin{eqnarray}
(\widetilde{R}(X, Y )Z)^{\perp} = (\widetilde \nabla_{X}h)(Y,Z) - (\widetilde \nabla_{Y} h)(X,Z),\\
 (\widetilde{R}^{*}(X, Y )Z)^{\perp} = (\widetilde \nabla^{*}_{X}h^{*})(Y,Z) - (\widetilde \nabla^{*}_{Y} h^{*})(X,Z),
\end{eqnarray}
\begin{eqnarray}
g(R^{\perp}(X,Y)\xi, \eta)&=& g\tilde{g}(\widetilde{R}^{\perp}(X,Y)\xi,\eta) +  g([A^{*}_{\xi}, A_{\eta}]X,Y) ,\\
g(R^{*\perp}(X,Y)\xi, \eta)&=& \tilde{g}(\widetilde{R}^{*\perp}(X,Y)\xi,\eta) +  g([A_{\xi}, A^{*}_{\eta}]X,Y).
\end{eqnarray}
For an $n$-dimensional statistical submanifold $(M, \nabla, g)$, we define
\begin{eqnarray}
S = \frac{1}{2}\{R+R^{*}\}, \quad S^{\perp}=\frac{1}{2}\{R^{\perp} + R^{*\perp}\}.
\end{eqnarray}
we call $S \in \Gamma(TM^(1,3))$ the statistical curvature tensor field of $(M, \nabla, g)$.
The statistical Ricci curvature tensor, denoted by $L$, is defined as
\begin{eqnarray}
L(Y , Z) = {\rm trace}\{X\rightarrow S(X, Y )Z\}.
\end{eqnarray}
 The statistical scalar curvature, denoted by $\rho^{S}$, is defined as
\begin{eqnarray}
\rho^{S} = {\rm trace}_{g}L.
\end{eqnarray}
The normalized scalar curvature $\rho$ is defined to be
\begin{eqnarray}
\rho=\frac{2}{n(n - 1)}\sum_{1\leq i<j\leq n}[g(R(e_i, e_j)e_j , e_i) + g(R^{*}(e_i, e_j)e_j , e_i)],
\end{eqnarray}
when $n = 2$, it is just the Gauss curvature $G$. To be distinct, the usual normalized scalar curvature
corresponding to the Levi-Civita connection is denoted by $\rho^{\circ}$, i.e.,
\begin{eqnarray}
\rho^{\circ} =\frac{2}{n(n - 1)}\sum_{1\leq i<j\leq n} g(R^{\circ}(e_i, e_j)e_j , e_i),
\end{eqnarray}
where $R^{\circ}$ is the usual curvature tensor on $M$. Denote by $\widetilde{R}^{\circ}$ the usual curvature tensor on $\widetilde {M}$, $\widetilde{\rho}^{\circ}$  is defined to be
\begin{eqnarray}
\widetilde{\rho}^{\circ} =\frac{2}{n(n - 1)}\sum_{1\leq i<j\leq n} g(\widetilde{R}^{\circ}(e_i, e_j)e_j, e_i).
\end{eqnarray}
The normalized normal scalar curvature is defined to be
\begin{eqnarray}
\rho^{\perp}=\frac{2}{n(n-1)}\bigg\{\sum_{1\leq i,j\leq n}\sum_{1\leq r,s\leq m}[g(R^{\perp}(e_i, e_j)\xi_r, \xi_s) + g(R^{*\perp}(e_i, e_j)\xi_r, \xi_s)]\bigg\}^{1/2}
\end{eqnarray}

\subsection{Holomorphic statistical manifold}\label{S3.3}

A $2m$-dimensional statistical manifold $\widetilde{M}$ is called  holomorphic statistical manifold \cite{FH16} if it is endowed with an endomorphism $J$ of the tangent bundle, a Riemannian metric $\tilde{g}$ and a fundamental form $\omega$ given by $\omega(X, Y ) =\tilde{g}(X, JY )$ such that $J^2 = -Id$ and
$\widetilde{\nabla} = 0$, for any vector fields $X$ and $Y$. Since $\omega$ is skew-symmetric, we have 
$\tilde{g}(X, JY ) =-\tilde{g}(JX,Y)$.

A holomorphic statistical manifold $\widetilde{M}$ is said to be of constant holomorphic curvature $c \in \mathbb{R}$ \cite{FH16} if the following curvature equation holds :
\begin{eqnarray}
\widetilde{R}(X, Y )Z &=&\frac{c}{4}\big\{ \tilde{g}(Y,Z)X - \tilde{g}(X,Z)Y + \tilde{g}(X, JZ)JY\nonumber \\
&&\quad -\tilde{g}(Y, JZ)JX + 2\tilde{g}(X, JY )JZ\big\}.
\end{eqnarray}

With respect to the behavior of the tangent spaces under the almost complex structure $J$, submanifolds of a Hermitian manifold fall into two fundamental categories, namely, invariant submanifolds and totally real submanifolds. Note that a totally real submanifold of maximal dimension is called a Lagrangian submanifold.

\section{Statistical submanifolds in statistical space forms}\label{S4}

\subsection{Wintgen Inequality}\label{S4.1}

For submanifolds in Riemannian space forms, the DDVV (or Wintgen) inequality provides a pointwise relation among the scalar curvature, the mean curvature, and the scalar normal curvature. Wintgen first proved it \cite{Win21} for surfaces of codimension two and later extended it to higher codimensions by Rouxel \cite{Rou18} and independently by Guadalupe and Rodriguez \cite{Gua13}. De Smet et al. \cite{Smet10} subsequently established the result for arbitrary dimension in codimension two and proposed a conjecture for general codimension, which was later settled independently by Ge and Tang \cite{Ge11} and Lu \cite{Lu14}. Submanifolds attaining equality in the DDVV inequality at all points are called Wintgen ideal submanifolds, and in dimension two they are also referred to as super-conformal surfaces.

For any statistical surface $M^2$ in $4$-dimensional statistical manifold $(\widetilde{M}^4, \widetilde{\nabla},\tilde{g})$ of constant curvature
$c$, it was shown by Aydin and Mihai in \cite{Aydin15} that
\begin{eqnarray}\label{4.1.1}
|G^{\perp}|\leq\frac{1}{2}(|H|^2+|H^*|^2)+G-c+2(\widetilde{K}^{\circ}(e_{1} \wedge e_{2})-G^0),
\end{eqnarray}
where $G$ and $G^{\perp}$ are the Gauss curvature and the normal Gauss curvature determined by the
connection $\widetilde{\nabla}$, respectively. $\widetilde{K}^0$ and $G^0$ are the sectional curvature on $\widetilde{M}^4$ and $M^2$ corresponding to the Levi-Civita connection, respectively. $H$ and $H^*$ are the mean curvature vector defined by the connection $\widetilde{\nabla}$ and $\widetilde{\nabla}^{*}$, respectively.

Afterwards, for any statistical submanifold $M$ in statistical manifold $\widetilde{M}^{n+m}$ of constant curvature $c$, they proved the following generalized Wintgen inequality in \cite{Aydin17},
\begin{eqnarray}\label{4.1.2}
\rho^{\perp}\leq \frac{3}{2}(|H|^2 + |H^*|^2) + 24|H^0|^2 + 3(\rho - c) + 30(\widetilde{\rho}^0 - \rho^0),
\end{eqnarray}
where $\rho$ and $\rho^{\perp}$ are the normalized scalar curvature and the normalized normal scalar curvature determined by the connection $\widetilde{\nabla}$, respectively. $\rho^0$ and $\widetilde{\rho}^0$ are the normalized scalar curvature and an extrinsic
curvature corresponding to the Levi-Civita connection, respectively. $H^0$ is the usual mean curvature vector.

When $m = n = 2$,
\begin{eqnarray}\label{4.1.3}
\rho^{\perp} = |G^{\perp}|, \quad \rho = G, \quad \rho^{\circ} = G^{\circ}, \quad \widetilde{\rho}^{\circ} = \widetilde{K}^0(e_1 \wedge e_2).
\end{eqnarray}
Note that (\ref{4.1.1}) is stronger than (\ref{4.1.2}).

The following inequality of Wintgen type, a generalization of (\ref{4.1.1}), is given below \cite{Wan23}:

\begin{theorem}\cite{Wan23}\label{4.1.th}
Let $M$ be a statistical submanifold in statistical manifold $(\widetilde{M}^{n+m}, \widetilde{\nabla}, \tilde{g})$ of constant
curvature $c$. Then
\begin{eqnarray}\label{4.1.4}
\rho^{\perp} \leq \frac{1}{2}(|H|^2 + |H^{*}|^2)+ (\rho - c) + 2(\widetilde{\rho}^0 - \rho^{\circ}).
\end{eqnarray}
\end{theorem}

To establish Theorem \ref{4.1.th}, we make use of the following algebraic inequality, which was proved in \cite{Wan23}:

\begin{proposition}\cite{Wan23}
For statistical submanifolds in statistical manifolds of constant curvature, (\ref{4.1.4}) holds if
and only if the trace-less part $\{{\AA}_{\xi_{r}} | r = 1,2,\cdots, m\}$ and $\{{\AA}^{*}_{\xi_{r}} | r = 1,2,\cdots, m\}$ of the imbedding curvature tensors satisfy
\begin{eqnarray}
\sum_{r,s=1}^{m}||[{\AA}_{\xi_{r}}, {\AA}^{*}_{\xi_{s}}]+ [{\AA}^{*}_{\xi_{r}}, {\AA}_{\xi_{s}}]||^{2}\leq \bigg(\sum_{r=1}^{m}(||{\AA}_{\xi_{r}}||^{2} + ||{\AA}^{*}_{\xi_{r}}||^{2})\bigg)^{2}
\end{eqnarray}
\end{proposition}

In analogy with the Riemannian setting, we define statistical submanifolds that realize equality in \eqref{4.1.4} at every point to be Wintgen ideal statistical submanifolds. The result stated below may be regarded as a generalization of the characterization obtained in \cite{Smet10}, where it is proved that a Wintgen ideal submanifold of codimension two in the Riemannian case is totally umbilical provided its mean curvature is a nonzero constant.

\begin{theorem}\cite{Wan23}
Let  $f:(M, \nabla,g) \to (\widetilde{M}, \widetilde{\nabla}, \tilde{g})$ be a Wintgen ideal statistical submanifold of ${n+2}$-dimensional $\widetilde{M}$. If  $H$ and $H^*$ are parallel, i.e., $\nabla H=0=\nabla H^*$ and $\nabla^{*} H=0=\nabla^{*} H^*$), then either $|H| + |H^*| = 0$, or $f$ is doubly totally umbilical (i.e., $h = H\otimes g$ and $h^{*} = H^{*}\otimes g$).
\end{theorem}

M.N. Boyom et al. \cite{Boy17} derived a generalized Wintgen-type inequality for Lagrangian submanifolds in holomorphic statistical space forms. Moreover, they characterized the cases in which the submanifold is minimal or the mean curvature vector $H$ is proportional to $H^{*}$.

\begin{theorem}\cite{Boy17}
Let $M$ be a Lagrangian submanifold of a holomorphic statistical space form $\widetilde{M}(c)$. Then
\begin{eqnarray}
(\rho^{\perp})^{2} \geq \frac{c}{n(n - 1)} (\rho -\frac{c}{4}) +\frac{c}{(n - 1)^{2}}[\tilde{g}(H^{*},H) - ||H|| ||H^{*}||].
\end{eqnarray}
\end{theorem}

\begin{corollary} \cite{Boy17}
Let $M$ be a Lagrangian submanifold of a negatively curved holomorphic statistical space form $\widetilde{M}(c)$ with a flat normal bundle. If $\rho = \frac{c}{4}$, then $M$ is either minimal or $H$ is some scalar multiple of $H^*$.
\end{corollary}

\begin{proposition} \cite{Boy17}
Let $M$ be a Lagrangian submanifold of a holomorphic statistical space form $\widetilde{M}(c)$. If $\theta$ be the angle between $H$ and $H^{*}$, then
\begin{eqnarray}
(\rho^{\perp})^{2} \geq \frac{c}{n(n - 1)} (\rho -\frac{c}{4}) +\frac{c(\cos \theta -1)}{(n - 1)^{2}}[||H|| ||H^{*}||].
\end{eqnarray}
\end{proposition}

\begin{corollary} \cite{Boy17}
Let $M$ be a Lagrangian submanifold of a holomorphic statistical space form $\widetilde{M}(c)$.
\begin{enumerate}
\item If $H$ and $H^{*}$ are parallel, then
\begin{eqnarray}
(\rho^{\perp})^{2} \geq \frac{c}{n(n - 1)} (\rho -\frac{c}{4}).
\end{eqnarray}
\item If $H$ and $H^{*}$ are perpendicular, then
\begin{eqnarray}
(\rho^{\perp})^{2} \geq \frac{c}{n(n - 1)} (\rho -\frac{c}{4}) -\frac{c}{(n - 1)^{2}}||H|| ||H^{*}||.
\end{eqnarray}
\end{enumerate}
\end{corollary}

A comprehensive survey on recent developments in the Wintgen inequality and Wintgen ideal submanifolds can be read in \cite{chen21}.

\subsection{Chen-Ricci Inequality}\label{S4.2}

Nash's celebrated embedding theorem provided strong motivation for establishing optimal relationships between the intrinsic and extrinsic invariants of Riemannian submanifolds, which in turn led to the introduction of Chen invariants in the early 1990s. B.-Y. Chen \cite{c93} established fundamental inequalities for submanifolds in real space forms, widely known today as Chen inequalities. Moreover, a sharp relation between the Ricci curvature and the squared mean curvature for an $n$-dimensional Riemannian submanifold of a real space form was proved in \cite{c99} and is referred to as the Chen--Ricci inequality. Additionally, several inequalities for submanifolds of arbitrary codimension and for hypersurfaces in statistical manifolds of constant curvature have also been established in \cite{Aydin15}:

\begin{proposition} \cite{Aydin15}
Let $M$ be a statistical hypersurface of an $(n + 1)$-dimensional statistical manifold $\widetilde{M}(c)$ of constant curvature $c \in \mathbb{R}$. Then, we have
\begin{eqnarray}
2\tau \geq n (n - 1) c + n^{2} ||H|| ||H^{*}|| - ||h|| ||h^{*}||,
\end{eqnarray}
where $\tau$ is the scalar curvature of $M$.
\end{proposition}

\begin{theorem}\cite{Aydin15}
Let $M$ be an $n$-dimensional statistical submanifold of an $m$-dimensional statistical manifold $\widetilde{M}(c)$ of constant curvature $c \in \mathbb{R}$. For each unit $X \in T_{p}(M)$, we have
\begin{eqnarray}
Ric(X) \geq 2 Ric^{\circ}(X) - \frac{n^{2}}{8}\tilde{g}(H,H) - \frac{n^{2}}{8}\tilde{g}(H^{*},H^{*}) + (n - 1)c - 2(n -1) \max \widetilde{K}^{\circ}(X \wedge \cdot).
\end{eqnarray}
Here $Ric$ denotes the Ricci curvature of the affine connection $\nabla$ on $M$, while $Ric^{\circ}$ represents the Ricci curvature associated with the Levi-Civita connection on $M$. Moreover, $ \max \widetilde{K}^{\circ}(X \wedge \cdot)$ denotes the maximum value of the sectional curvature of $\widetilde{M}(c)$, with respect to the Levi-Civita connection, taken over all $2$-plane sections of the tangent space $T_{p}M$ that contain the vector $X$.
\end{theorem}

\begin{corollary}\cite{Aydin15}
Let $M$ be an $n$-dimensional statistical submanifold of an $m$-dimensional statistical manifold $\widetilde{M}(c)$. For each unit $X \in T_{p}(M)$, we have
\begin{eqnarray}
Ric(X) \geq 2 Ric^{\circ}(X) + \frac{n^{2}}{4}\tilde{g}(H,H^{*})+ (n - 1)c - 2(n -1) \max \widetilde{K}^{\circ}(X \wedge \cdot).
\end{eqnarray}
\end{corollary}
Similar inequalities can be stated for the Ricci curvature $Ric^{*}$.

\subsection{Generalized Euler Inequality}

For a surface in Euclidean three-space, the squared mean curvature is greater than or equal to the Gaussian curvature at every point, a relation commonly referred to as the Euler inequality. Moreover, totally umbilical surfaces-namely, open portions of planes or round spheres-are precisely characterized by the equality case. This classical and elegant result has since been extended and generalized in a variety of geometric settings. N. Satoh et al. \cite{Satoh21} established a generalized Euler-type inequality for submanifolds in statistical manifolds without imposing additional assumptions on the ambient space.

\begin{proposition}\cite{Satoh21}\label{4.3.prop}
For a statistical submanifold $(M,\nabla, g)$ in a statistical manifold $(\widetilde{M}, \widetilde{\nabla}, \tilde{g})$, we have
\begin{eqnarray}
||H||^{2} + ||H^{*}||^2 \geq \frac{8}{n^{2}} \{2Ric^{\circ}(X, X) - L(X, X)-\sum^{n}_{j=2}(2\widetilde{K}^{\circ}(X \wedge e_j ) -\widetilde{K}(X \wedge e_j))\},
\end{eqnarray}
where $\{X = e_1, e_2, \cdots, e_{n}\}$ is an orthonormal basis of $T_{p}M$. The equality holds at $p \in M$ if and only if $2h_{11} = n\ H$, $2h^{*}_{11}= n  \ H^{*}$ and $h_{1 j} = 0$, $h^{*}_{1 j}= 0$ hold at $p \in M$ for $j = 2, \cdots, n$.
\end{proposition}

The conclusion follows directly from Proposition \ref{4.3.prop}:

\begin{theorem}\cite{Satoh21}\label{4.3.th}
For a statistical submanifold $(M,\nabla, g)$ in a statistical manifold $(\widetilde{M}, \widetilde{\nabla}, \tilde{g})$, we have
\begin{eqnarray}
||H||^{2} + ||H^{*}||^2 \geq \frac{8}{n^{2}} \{2\rho^{\circ} - \rho^{S}-2\sum_{1\leq i <j\leq n}(2\widetilde{K}^{\circ}(e_{i} \wedge e_j ) -\widetilde{K}(e_{i} \wedge e_j))\}.
\end{eqnarray}
The equality holds at $p\in M$ if and only if either
\begin{enumerate}
\item $n \geq 3$ and $p$ is a doubly totally-geodesic point or
\item  $n = 2$ and $p$ is a doubly totally-umbilical point.
\end{enumerate}
\end{theorem}

\begin{remark}
If $(\widetilde{M}, \widetilde{\nabla}, \tilde{g})$ is of constant statistical sectional curvature $c$, then
\begin{eqnarray}
||H||^{2} + ||H^{*}||^2 \geq \frac{8}{n^{2}} \{2\rho^{\circ} - \rho^{S}-2\sum_{1\leq i <j\leq n}(2\widetilde{K}^{\circ}(e_{i} \wedge e_j ) -n(n-1)\frac{c}{2})\}.
\end{eqnarray}
\end{remark}

\begin{example}
Let $(\mathbb{R}^{3},\nabla, g)$ be a $3$-dimensional statistical manifold of constant statistical sectional curvature 0, but not of constant
curvature (see \cite{Satoh21}). A surface $M$ in $(\mathbb{R}^{3},\nabla, g)$ is doubly totally-umbilic if and only if there exists
$c_i \in \mathbb{R}$ such that $M$ is a part of $\{x_3 = c_3\}$ or a plane containing $\{(x_1, x_2, x_3) =(c_1, c_2, x_3) | x_3 \in \mathbb{R}\}$. Such an $M$ satisfies the equality condition of Theorem \ref{4.3.th}.
\end{example}

\begin{example}
Let $((\mathbb{R}^+)^3,\nabla, g)$ statistical manifold of constant curvature 0 (see \cite{Satoh21}). A surface $M$ in $((\mathbb{R}^+)^3,\nabla, g)$ is doubly totally-umbilical if and only if either
\begin{enumerate}
\item $M$ is a part of $\{x_1 = c_1\}$, $\{x_2 = c_2\}$, $\{x_3 =c_3\}$ for some $c_j \in  \mathbb{R}^+$,
\item $M$ is a part of a plane containing the $y_j$-axis, or
\item $M$ is a part of a sphere $\{(x_1)^2 + (x_2)^2 + (x_3)^2 = r^2\}$ for some $r > 0$. Such an $M$ satisfies the equality condition of Theorem \ref{4.3.th}.
\end{enumerate}
\end{example}

\section{Statistical submanifolds in Hessian space forms}\label{S5}

\subsection{Hessian manifolds of constant Hessian curvature}\label{S5.1}

A statistical structure $(\widetilde\nabla,\tilde g)$ of constant curvature $0$ is a Hessian structure (Section~\ref{S3.1}). Hessian structures arise naturally in information geometry: the exponential and mixture families are dually flat, and the Fisher metric is then the Hessian of a potential function. Furuhata first studied hypersurfaces of statistical manifolds \cite{F09}, and also described statistical hypersurfaces in the space of Hessian curvature zero \cite{F11}. Opozda \cite{Opozda15} developed a Bochner technique for statistical structures, and she introduced the sectional curvature \eqref{3.1.2} in \cite{Opozda16}. Hessian manifolds provide the ambient spaces for the results of this section.

Let $(\widetilde M^m,\widetilde\nabla,\tilde g)$ be a Hessian manifold, and put $\gamma=\widetilde\nabla-\widetilde\nabla^{\circ}$. The \emph{Hessian curvature tensor} of $\widetilde\nabla$ is
\begin{equation}\label{5.1.1}
\widetilde Q(X,Y)=[\gamma_X,\gamma_Y].
\end{equation}
Since $\widetilde R=\widetilde R^{*}=0$, the relation $\widetilde R+\widetilde R^{*}=2\widetilde R^{\circ}+2\widetilde Q$ shows that $\widetilde Q=-\widetilde R^{\circ}$. For a plane section $\pi$ with orthonormal basis $\{X,Y\}$, the number $\widetilde K_{H}(\pi)=\tilde g(\widetilde Q(X,Y)Y,X)$ is the \emph{Hessian sectional curvature}. A Hessian manifold has \emph{constant Hessian curvature} $c$ if its Hessian sectional curvature is the constant $c$. By Shima's theorem, in the normalization of \cite{chen09,mihai18,mihai20,mihai22} such a manifold is a Riemannian space form of constant sectional curvature $-c/4$ with respect to $\widetilde\nabla^{\circ}$:
\begin{equation}\label{5.1.2}
\widetilde R^{\circ}(X,Y)Z=-\frac{c}{4}\{\tilde g(Y,Z)X-\tilde g(X,Z)Y\}.
\end{equation}
We denote such a manifold by $\widetilde M^m(c)$. It is a statistical manifold of constant curvature $0$, so the results of Section~\ref{S4} apply to it with $c=0$. The Hessian sectional curvature, however, produces inequalities that carry more information.

\begin{example}
The Euclidean space $\mathbb R^m$ with its standard flat connection is a Hessian manifold of constant Hessian curvature $c=0$. Here $\gamma=0$ and $\widetilde\nabla=\widetilde\nabla^{*}=\widetilde\nabla^{\circ}$.
\end{example}

\subsection{Gauss equation and intrinsic invariants}\label{S5.2}

Let $M^n$ be a statistical submanifold of $\widetilde M^m(c)$ with induced statistical structure $(\nabla,g)$, dual connection $\nabla^{*}$, and second fundamental forms $h,h^{*}$ (Section~\ref{S3.2}). Let $\{e_1,\dots,e_n\}$ and $\{e_{n+1},\dots,e_m\}$ be orthonormal frames of $T_pM$ and $T_p^{\perp}M$, and set
\[
h^{\alpha}_{ij}=\tilde g(h(e_i,e_j),e_\alpha),\qquad h^{*\alpha}_{ij}=\tilde g(h^{*}(e_i,e_j),e_\alpha),
\]
\[
H=\frac1n\sum_{i=1}^{n}h(e_i,e_i),\qquad H^{*}=\frac1n\sum_{i=1}^{n}h^{*}(e_i,e_i).
\]
The Gauss equation \cite{Vos89} reads
\begin{equation}\label{5.2.1}
\tilde g(\widetilde R(X,Y)Z,W)=g(R(X,Y)Z,W)+\tilde g(h(X,Z),h^{*}(Y,W))-\tilde g(h^{*}(X,W),h(Y,Z)),
\end{equation}
and there is an analogous equation for $\widetilde R^{*}$ with the roles of $h$ and $h^{*}$ exchanged.

Denote by $K_0$ and $\tau_0$ the sectional and scalar curvatures of $(M,g)$, that is, with respect to the Levi-Civita connection $\nabla^{\circ}$. For a plane section $\pi=\mathrm{span}\{X,Y\}$ of $T_pM$ we use the sectional curvature of Hessian type,
\begin{equation}\label{5.2.2}
K(\pi)=\frac12\big[g(R(X,Y)Y,X)+g(R^{*}(X,Y)Y,X)\big]-g(R^{\circ}(X,Y)Y,X).
\end{equation}
It is Opozda's sectional curvature of $(M,\nabla,g)$ minus the Riemannian one. For a subspace $L\subset T_pM$ with orthonormal basis $\{e_1,\dots,e_r\}$ we set $\tau(L)=\sum_{1\le a<b\le r}K(e_a\wedge e_b)$, and $\tau=\tau(T_pM)$. Combining \eqref{5.2.1}, its dual, \eqref{5.1.2} and the Gauss equation of $(M,g)$ in $(\widetilde M,\tilde g)$, one obtains for orthonormal $e_i,e_j\in T_pM$
\begin{equation}\label{5.2.3}
K(e_i\wedge e_j)=\frac c2+K_0(e_i\wedge e_j)-\frac12\sum_{\alpha=n+1}^{m}\Big[h^{\alpha}_{ii}h^{\alpha}_{jj}-(h^{\alpha}_{ij})^2\Big]-\frac12\sum_{\alpha=n+1}^{m}\Big[h^{*\alpha}_{ii}h^{*\alpha}_{jj}-(h^{*\alpha}_{ij})^2\Big].
\end{equation}
Summing over $i<j$ gives
\begin{equation}\label{5.2.4}
\tau=\tau_0+\frac{n(n-1)c}{4}-\frac12\sum_{\alpha}\sum_{i<j}\Big[h^{\alpha}_{ii}h^{\alpha}_{jj}-(h^{\alpha}_{ij})^2\Big]-\frac12\sum_{\alpha}\sum_{i<j}\Big[h^{*\alpha}_{ii}h^{*\alpha}_{jj}-(h^{*\alpha}_{ij})^2\Big].
\end{equation}
Equations \eqref{5.2.3} and \eqref{5.2.4} are the starting point of all the inequalities below. Their proofs follow the classical scheme: subtract \eqref{5.2.3} (for suitable planes) from \eqref{5.2.4}, estimate the remaining quadratic expression in $h^{\alpha}_{ii}$ and $h^{*\alpha}_{ii}$ by an algebraic lemma, and then identify $\sum_i h^{\alpha}_{ii}=nH^{\alpha}$.

\begin{remark}
When $c=0$ and $\widetilde M=\mathbb R^m$, we have $h=h^{*}$ and $\nabla=\nabla^{*}=\nabla^{\circ}$, so $K\equiv 0$ and $\tau=0$. The inequalities below then reduce to Chen's classical inequalities for submanifolds of Euclidean space.
\end{remark}

\subsection{Euler and Chen--Ricci inequalities}\label{S5.3}

A. Mihai and I. Mihai \cite{mihai18} were the first to study statistical submanifolds of Hessian manifolds of constant Hessian curvature. For such submanifolds they established an Euler inequality and a Chen--Ricci inequality, both expressed through the Hessian sectional curvature of the ambient manifold. These are the Hessian analogues of Theorem~\ref{4.3.th} and of the Chen--Ricci inequality of Section~\ref{S4}, with the ambient curvature term $c$ replaced by the Hessian curvature and the Levi-Civita data kept separate from the dual-connection data.

\subsection{Chen first inequality}\label{S5.4}

Chen, A. Mihai and I. Mihai \cite{chen09} proved the first Chen-type inequality for statistical submanifolds of Hessian manifolds of constant Hessian curvature. It involves the invariant $\delta(2)$ and requires $n\ge 3$.

\begin{theorem}\cite{chen09}\label{5.4.th}
Let $M^n$ $(n\ge3)$ be a statistical submanifold of a Hessian manifold $\widetilde M^m(c)$ of constant Hessian curvature $c$. Then for every $p\in M$ and every plane section $\pi\subset T_pM$,
\begin{equation}\label{5.4.1}
\tau-K(\pi)\ \ge\ \tau_0-K_0(\pi)+\frac{(n+1)(n-2)}{4}\,c-\frac{n^{2}(n-2)}{4(n-1)}\big(\|H\|^{2}+\|H^{*}\|^{2}\big).
\end{equation}
Equality holds at $p$ if and only if, for a suitable orthonormal basis with $\pi=\mathrm{span}\{e_1,e_2\}$ and every $\alpha$,
\[
h^{\alpha}_{11}+h^{\alpha}_{22}=h^{\alpha}_{33}=\dots=h^{\alpha}_{nn},\qquad
h^{*\alpha}_{11}+h^{*\alpha}_{22}=h^{*\alpha}_{33}=\dots=h^{*\alpha}_{nn},
\]
together with $h^{\alpha}_{ij}=h^{*\alpha}_{ij}=0$ for all $i\ne j$ outside the pair $\{1,2\}$.
\end{theorem}

\begin{remark}
For $c=0$ and $\widetilde M=\mathbb R^m$, \eqref{5.4.1} becomes Chen's inequality $\delta_{M}\le \frac{n^2(n-2)}{2(n-1)}\|H\|^2$. Theorem~\ref{5.4.th} is the case $k=1$, $n_1=2$ of Theorem~\ref{5.6.th} below.
\end{remark}

\subsection{The invariant $\delta(2,2)$}\label{S5.5}

A. Mihai and I. Mihai \cite{mihai20} established a Chen inequality for $\delta(2,2)$, defined at $p$ by 
$$\delta(2,2)=\tau-\inf[K(\pi_1)+K(\pi_2)]$$ 
over mutually orthogonal plane sections $\pi_1,\pi_2$. It rests on the following algebraic lemma, which is proved by induction on $n$.

\begin{lemma}\cite{mihai20}
For $n\ge4$ and real numbers $a_1,\dots,a_n$,
\[
\sum_{1\le i<j\le n}a_ia_j-a_1a_2-a_3a_4\ \le\ \frac{n-3}{2(n-2)}\Big(\sum_{i=1}^{n}a_i\Big)^{2},
\]
with equality if and only if $a_1+a_2=a_3+a_4=a_5=\dots=a_n$.
\end{lemma}

\begin{theorem}\cite{mihai20}\label{5.5.th}
Let $M^n$ $(n\ge4)$ be a statistical submanifold of $\widetilde M^m(c)$. For every $p\in M$ and every pair of mutually orthogonal plane sections $\pi_1,\pi_2\subset T_pM$,
\[
\tau_0-K_0(\pi_1)-K_0(\pi_2)\ \le\ \tau-K(\pi_1)-K(\pi_2)+\frac{n^{2}(n-3)}{4(n-2)}\big(\|H\|^{2}+\|H^{*}\|^{2}\big)-\frac{(n^{2}-n-4)\,c}{4}.
\]
Equality holds if and only if, for a suitable basis with $\pi_1=\mathrm{span}\{e_1,e_2\}$, $\pi_2=\mathrm{span}\{e_3,e_4\}$ and every $\alpha$, one has $h^{\alpha}_{11}+h^{\alpha}_{22}=h^{\alpha}_{33}+h^{\alpha}_{44}=h^{\alpha}_{55}=\dots=h^{\alpha}_{nn}$, the same relations for $h^{*\alpha}$, and $h^{\alpha}_{ij}=h^{*\alpha}_{ij}=0$ for the remaining pairs $i\ne j$ (those other than $\{1,2\}$ and $\{3,4\}$).
\end{theorem}

\begin{corollary}\cite{mihai20}
Under the hypotheses of Theorem~\ref{5.5.th}, if at some $p\in M$ there are mutually orthogonal plane sections $\pi_1,\pi_2$ such that
\[
\big(\tau-K(\pi_1)-K(\pi_2)\big)-\big(\tau_0-K_0(\pi_1)-K_0(\pi_2)\big)<\frac{(n^{2}-n-4)\,c}{4},
\]
then $M$ is non-minimal in $\widetilde M^m(c)$, that is, $H\ne0$ or $H^{*}\ne0$.
\end{corollary}

\subsection{General Chen inequalities}\label{S5.6}

I. Mihai and R.-I. Mihai \cite{mihai22} treated all Chen invariants $\delta(n_1,\dots,n_k)$ at once. Let $k\ge1$ and let $n_1,\dots,n_k\ge2$ be integers with $n_1<n$ and $n_1+\dots+n_k\le n$. Put $N_0=0$ and $N_j=n_1+\dots+n_j$. Their proof uses the following generalization of the lemma above.

\begin{lemma}\cite{mihai22}
Let $n\ge3$, $k\ge1$, and $n_1,\dots,n_k$ be as above. Then for all real numbers $a_1,\dots,a_n$,
\[
\sum_{1\le i<j\le n}a_ia_j-\sum_{j=1}^{k}\ \sum_{N_{j-1}<\alpha_j<\beta_j\le N_j}a_{\alpha_j}a_{\beta_j}\ \le\ \frac{n+k-\sum_j n_j-1}{2\big(n+k-\sum_j n_j\big)}\Big(\sum_{i=1}^{n}a_i\Big)^{2}.
\]
Equality holds if and only if $\sum_{\alpha_j=N_{j-1}+1}^{N_j}a_{\alpha_j}=a_{N_k+1}=\dots=a_n$ for every $j=1,\dots,k$.
\end{lemma}

\begin{theorem}\cite{mihai22}\label{5.6.th}
Let $M^n$ be a statistical submanifold of $\widetilde M^m(c)$. For every $p\in M$ and all mutually orthogonal subspaces $L_1,\dots,L_k\subset T_pM$ with $\dim L_j=n_j$,
\begin{align*}
\tau-\sum_{j=1}^{k}\tau(L_j)\ \ge\ &\tau_0-\sum_{j=1}^{k}\tau_0(L_j)+\Big[n(n-1)-\sum_{j=1}^{k}n_j(n_j-1)\Big]\frac c4\\
&-\frac{n^{2}\big(n+k-\sum_j n_j-1\big)}{4\big(n+k-\sum_j n_j\big)}\big(\|H\|^{2}+\|H^{*}\|^{2}\big).
\end{align*}
Equality holds if and only if, for a suitable basis adapted to the $L_j$ and for every $\alpha$, the diagonal entries of $h^{\alpha}$ and of $h^{*\alpha}$ satisfy the equality conditions of the preceding lemma, and $h^{\alpha}_{ij}=h^{*\alpha}_{ij}=0$ whenever $i\ne j$ do not lie in the same $L_j$.
\end{theorem}

The cases $(k;n_1)=(1;2)$ and $(k;n_1,n_2)=(2;2,2)$ give Theorems~\ref{5.4.th} and \ref{5.5.th}, since $n+k-\sum_jn_j-1$ equals $n-2$, respectively $n-3$. A corollary in \cite{mihai22} gives the corresponding Chen--Ricci-type consequence for the Ricci curvature.

\subsection{Casorati curvature inequalities}\label{S5.7}

Siddiqui, Ahmad and \"Ozel \cite{aliya19} studied Hessian and Einstein--Hessian manifolds and obtained optimal inequalities for statistical submanifolds of Hessian manifolds of constant Hessian curvature. In these inequalities the normalized scalar curvature, an intrinsic invariant, is bounded in terms of generalized normalized Casorati curvatures, which are extrinsic invariants. The proofs use an algebraic optimization technique going back to Tripathi.

\subsection{Wintgen-type inequalities}\label{S5.8}

Aydin, A. Mihai and I. Mihai \cite{Aydin17} proved the generalized Wintgen inequality \eqref{4.1.2} for statistical manifolds of constant curvature $c$. A Hessian manifold of constant Hessian curvature is a statistical manifold of constant curvature $0$, so that inequality holds on $\widetilde M^m(c)$ with the constant-curvature term equal to zero. The Hessian curvature tensor $\widetilde Q$ is, however, not seen by \eqref{4.1.2}. This is one reason why the Hessian-curvature versions of the Wintgen, Chen and Casorati inequalities were developed separately.

\section{Statistical submanifolds in statistical quasi-space forms}\label{S6}

\subsection{Statistical manifolds of quasi-constant curvature}\label{S6.1}

Chen and Yano \cite{CY72} introduced the notion of quasi-constant curvature for Riemannian manifolds. It is a natural extension of constant curvature in which a unit vector field $P$ is allowed to distort the curvature. Aytimur and \"Ozg\"ur \cite{AO18.2} transplanted this notion to statistical manifolds, and the resulting ambient spaces are the subject of this section.

A statistical manifold $(\widetilde M^{\,n+m},\widetilde\nabla,\tilde g)$ is of \emph{quasi-constant curvature} if the curvature tensor of $\widetilde\nabla$ has the form
\begin{align}\label{6.1.1}
\widetilde R(X,Y)Z={}&a\{\tilde g(Y,Z)X-\tilde g(X,Z)Y\}\nonumber\\
&+b\{\eta(Y)\eta(Z)X-\tilde g(X,Z)\eta(Y)P+\tilde g(Y,Z)\eta(X)P-\eta(X)\eta(Z)Y\},
\end{align}
where $a,b$ are smooth functions, $P$ is a unit vector field and $\eta(X)=\tilde g(X,P)$ \cite{AO18.2,Ayt23}. If $b=0$, then $\widetilde M$ is a statistical manifold of constant curvature $a$, that is, a statistical space form as in Section~\ref{S4}. Since $$\tilde g(\widetilde R^{*}(X,Y)Z,W)=-\tilde g(Z,\widetilde R(X,Y)W),$$ the dual structure $(\widetilde\nabla^{*},\tilde g)$ is again of quasi-constant curvature, with the same $a$, $b$, $P$. Consequently the statistical curvature tensor $$\widetilde S=\frac12(\widetilde R+\widetilde R^{*})$$ also has the form \eqref{6.1.1} \cite{aliya20}. For orthonormal $X,Y$ the sectional curvature \eqref{3.1.2} of the ambient manifold is therefore
\begin{equation}\label{6.1.2}
\widetilde K^{\widetilde\nabla,\widetilde\nabla^{*}}(X\wedge Y)=a+b\{\eta(X)^2+\eta(Y)^2\}.
\end{equation}
We decompose $P=P^{T}+P^{\perp}$ along a submanifold $M^n$, and we write $\|P^{T}\|^2=\sum_{i=1}^{n}\eta(e_i)^2$.

\begin{example}\cite{AO18.2}
Let $\big(I\times N^{n}(c),\nabla,g\big)$ be the dualistic product of a one-dimensional statistical manifold $(I,dt^2)$ and a statistical manifold $N^n(c)$ of constant curvature $c$. Then $g=dt^2+g_N$, and \eqref{6.1.1} holds with $P=\partial/\partial t$ and constant functions $a=b=c$.
\end{example}

\begin{example}\cite{aliya20}
Let $(\mathbb R,\nabla^{\mathbb R},dz^2)$ be the trivial statistical manifold and let $\mathbb R^2(-1)$ be a $2$-dimensional statistical manifold of constant curvature $-1$. By \cite{AO18.2}, the product $\mathbb R\times\mathbb R^2(-1)$ is a statistical manifold of quasi-constant curvature with $a=b=-1$. In this example the curvature does not simply reduce to a constant, and the extra term in \eqref{6.1.1} is needed.
\end{example}

\subsection{Gauss equation and the two scalar curvatures}\label{S6.2}

Let $M^n$ be a statistical submanifold of $\widetilde M^{n+m}$ with second fundamental forms $h,h^{*}$ and mean curvature vectors $H,H^{*}$, notation as in Section~\ref{S5.2}. We write $K^{\nabla,\nabla^{*}}$ and $\tau^{\nabla,\nabla^{*}}$ for Opozda's sectional and scalar curvatures of $(M,\nabla,g)$, that is, the averages $\frac12(R+R^{*})$ of the dual curvatures. We write $K$ and $\tau$ for the Hessian-type curvatures $K=K^{\nabla,\nabla^{*}}-K_0$ of \eqref{5.2.2}, where the subscript $0$ refers to the Levi-Civita connection. Both pairs of invariants occur below, because the Ricci and Casorati inequalities use the first pair while the Chen-type inequalities use the second.

The Gauss equations \eqref{5.2.1} and \eqref{6.1.2} give, for orthonormal $e_i,e_j\in T_pM$,
\begin{equation}\label{6.2.1}
K^{\nabla,\nabla^{*}}(e_i\wedge e_j)=a+b\{\eta(e_i)^2+\eta(e_j)^2\}+\frac12\sum_{\alpha}\big(h^{*\alpha}_{ii}h^{\alpha}_{jj}+h^{\alpha}_{ii}h^{*\alpha}_{jj}-2h^{\alpha}_{ij}h^{*\alpha}_{ij}\big),
\end{equation}
and therefore
\begin{equation}\label{6.2.2}
2\tau^{\nabla,\nabla^{*}}=n(n-1)a+2(n-1)b\|P^{T}\|^2+n^{2}\tilde g(H,H^{*})-\sum_{\alpha}\sum_{i,j}h^{\alpha}_{ij}h^{*\alpha}_{ij}.
\end{equation}
With $H^{0}=\frac12(H+H^{*})$ and $h^{0}=\frac12(h+h^{*})$, the identity $4\|H^{0}\|^2=\|H\|^2+\|H^{*}\|^2+2\tilde g(H,H^{*})$ turns \eqref{6.2.2} into the form used in \cite{Ban21}, and the second Gauss equation for the Levi-Civita connection gives
\begin{align}\label{6.2.3}
K(e_i\wedge e_j)={}&a+b\{\eta(e_i)^2+\eta(e_j)^2\}+K_0(e_i\wedge e_j)-2\widetilde K_0(e_i\wedge e_j)\nonumber\\
&-\frac12\sum_{\alpha}\Big[h^{\alpha}_{ii}h^{\alpha}_{jj}-(h^{\alpha}_{ij})^2+h^{*\alpha}_{ii}h^{*\alpha}_{jj}-(h^{*\alpha}_{ij})^2\Big],
\end{align}
where $\widetilde K_0$ is the sectional curvature of the ambient Levi-Civita connection. Summing \eqref{6.2.3} over $i<j$ gives the analogous formula for $\tau$ with $a\,n(n-1)/2+b(n-1)\|P^T\|^2$ in place of the constants \cite{Ayt23}. These equations are the quasi-constant analogues of \eqref{5.2.3} and \eqref{5.2.4}. For $b=0$ they give the corresponding formulas for statistical space forms, and the Hessian formulas of Section~\ref{S5.2} correspond to $a=b=0$ together with the extra ambient term $-2\widetilde K_0=c/2$.

\subsection{Chen--Ricci inequality statistical submanifolds}\label{S6.3}

For a unit vector $X\in T_pM$ and an orthonormal basis $e_1=X,e_2,\dots,e_n$ of $T_pM$, put
\[
\mathrm{Ric}^{\nabla,\nabla^{*}}(X)=\sum_{i=2}^{n}K^{\nabla,\nabla^{*}}(X\wedge e_i),
\]
and let $\mathrm{Ric}^{0}(X)$ be the Ricci curvature of $(M,g)$ in the direction $X$. Aytimur and \"Ozg\"ur \cite{AO18.2} proved the following statistical version of Chen's Ricci inequality, which generalizes the inequality of Aydin, Mihai and Mihai for statistical manifolds of constant curvature \cite{Aydin15}.

\begin{theorem}\cite{AO18.2}\label{6.3.th}
Let $M^n$ be a statistical submanifold of a statistical manifold $\widetilde M^{n+m}$ of quasi-constant curvature. For every unit vector $X\in T_pM$,
\begin{align}\label{6.3.1}
\mathrm{Ric}^{\nabla,\nabla^{*}}(X)\ \ge\ &2\,\mathrm{Ric}^{0}(X)+(n-1)a+b\big\{\|P^{T}\|^2+(n-2)\eta(X)^2\big\}\nonumber\\
&-2\sum_{i=2}^{n}\widetilde K_0(X\wedge e_i)-\frac{n^{2}}{8}\big(\|H\|^2+\|H^{*}\|^2\big).
\end{align}
Equality holds if and only if $h(X,X)=\frac n2 H$, $h^{*}(X,X)=\frac n2 H^{*}$ and $h(X,Y)=h^{*}(X,Y)=0$ for all $Y\perp X$ in $T_pM$.
\end{theorem}

For $b=0$ one recovers the inequality of \cite{Aydin15}. The proof bounds $$\sum_{i\ge2}h^{\alpha}_{11}h^{\alpha}_{ii}\le\frac{n^2}{4}(H^{\alpha})^2$$ for each normal direction $\alpha$, and likewise for $h^{*}$. The factor $\frac12$ in front of these sums in \eqref{6.2.3} then produces the constant $n^2/8$.

Siddiqui, Shahid and Lee \cite{aliya20} gave a different proof of Theorem~\ref{6.3.th}, using Oprea's optimization method on submanifolds instead of the curvature tensors of the dual connections. They work with the statistical curvature tensor, and for each normal direction $\alpha$ they solve the constrained extremum problem
\[
\max\ \sum_{i=2}^{n}h^{\alpha}_{11}h^{\alpha}_{ii}\qquad\text{subject to}\qquad\sum_{i=1}^{n}h^{\alpha}_{ii}=\text{const}.
\]
The unique critical point has $h^{\alpha}_{11}=\sum_{i\ge2}h^{\alpha}_{ii}$, and the Hessian test shows that it is the global maximum, which gives \eqref{6.3.1} together with the equality case. The paper also records the corollaries that follow from $4\|H^{0}\|^2=\|H\|^2+\|H^{*}\|^2+2\tilde g(H,H^{*})$. In particular, if $M$ is minimal with respect to the Levi-Civita connection, the term $-\frac{n^2}{8}(\|H\|^2+\|H^*\|^2)$ in \eqref{6.3.1} is replaced by $+\frac{n^2}{4}\tilde g(H,H^{*})$ \cite{aliya20}. The same article contains examples built on statistical models, among them the Freund bivariate mixture exponential family and the product $\mathbb R\times\mathbb R^2(-1)$ of Section~\ref{S6.1}.

\subsection{Generalized Wintgen inequality}\label{S6.4}

In addition to Theorem~\ref{6.3.th}, Aytimur and \"Ozg\"ur \cite{AO18.2} extended the generalized Wintgen inequality for statistical submanifolds of statistical manifolds of constant curvature \cite{Aydin17} (Section~\ref{S4}) to ambient manifolds of quasi-constant curvature. The statement has the same structure as in Section~\ref{S4}, with the constant curvature term replaced by the quantities $a$, $b$ and $\eta$ of \eqref{6.1.2}, and the inequality reduces to the earlier one for $b=0$.

\subsection{Chen first inequality and the invariant $\delta(2,2)$}\label{S6.5}

Aytimur \cite{Ayt23} obtained the Chen-type inequalities of Section~\ref{S5} for ambient manifolds of quasi-constant curvature. The proofs follow those of Section~\ref{S5}. One uses \eqref{6.2.3} for suitable planes and its sum for $\tau$, then applies the algebraic lemmas of I.~Mihai and R.-I.~Mihai for $\delta(2)$ and $\delta(2,2)$. Here $\widetilde\tau_0=\sum_{i<j}\widetilde K_0(e_i\wedge e_j)$ is the scalar curvature of the ambient Levi-Civita connection along $T_pM$.

\begin{theorem}\cite{Ayt23}\label{6.5.th}
Let $M^n$ $(n\ge3)$ be a statistical submanifold of a statistical manifold of quasi-constant curvature. Then for every plane section $\pi=\mathrm{span}\{e_1,e_2\}\subset T_pM$,
\begin{align*}
\tau_0-K_0(\pi)\ \le\ &\tau-K(\pi)-\frac{(n-2)(n+1)}{2}\,a-b\big\{(n-1)\|P^{T}\|^2-\eta(e_1)^2-\eta(e_2)^2\big\}\\
&+\frac{n^{2}(n-2)}{4(n-1)}\big(\|H\|^2+\|H^{*}\|^2\big)+2\big(\widetilde\tau_0-\widetilde K_0(\pi)\big).
\end{align*}
Equality holds if and only if, for every $\alpha$, $h^{\alpha}_{11}+h^{\alpha}_{22}=h^{\alpha}_{33}=\dots=h^{\alpha}_{nn}$, $h^{*\alpha}_{11}+h^{*\alpha}_{22}=h^{*\alpha}_{33}=\dots=h^{*\alpha}_{nn}$, and $h^{\alpha}_{ij}=h^{*\alpha}_{ij}=0$ for $i\ne j$ with $\{i,j\}\ne\{1,2\}$.
\end{theorem}

\begin{theorem}\cite{Ayt23}\label{6.5.th2}
Let $M^n$ $(n\ge4)$ be a statistical submanifold of a statistical manifold of quasi-constant curvature. For mutually orthogonal plane sections $\pi_1=\mathrm{span}\{e_1,e_2\}$ and $\pi_2=\mathrm{span}\{e_3,e_4\}$ in $T_pM$,
\begin{align*}
\tau_0-K_0(\pi_1)-K_0(\pi_2)\ \le\ &\tau-K(\pi_1)-K(\pi_2)-\frac{n^{2}-n-4}{2}\,a\\
&-b\Big\{(n-1)\|P^{T}\|^2-\sum_{i=1}^{4}\eta(e_i)^2\Big\}+\frac{n^{2}(n-3)}{4(n-2)}\big(\|H\|^2+\|H^{*}\|^2\big)\\
&+2\big(\widetilde\tau_0-\widetilde K_0(\pi_1)-\widetilde K_0(\pi_2)\big).
\end{align*}
Equality holds if and only if $h^{\alpha}_{11}+h^{\alpha}_{22}=h^{\alpha}_{33}+h^{\alpha}_{44}=h^{\alpha}_{55}=\dots=h^{\alpha}_{nn}$, the same relations hold for $h^{*\alpha}$, and $h^{\alpha}_{ij}=h^{*\alpha}_{ij}=0$ for $i\ne j$ with $\{i,j\}\notin\{\{1,2\},\{3,4\}\}$.
\end{theorem}

When $b=0$ the manifold is a statistical manifold of constant curvature $a$, and the two inequalities reduce to the corresponding Chen inequalities for statistical space forms. When $\widetilde M$ is a Hessian manifold of constant Hessian curvature $c$, we have $a=b=0$ and $-2\widetilde K_0=c/2$ per plane, so Theorems~\ref{6.5.th} and \ref{6.5.th2} reduce to Theorems~\ref{5.4.th} and \ref{5.5.th}.

\subsection{Optimal inequalities involving Casorati curvatures}\label{S6.6}

Bansal, Uddin and Shahid \cite{Ban21} proved Chen's optimal inequalities between the normalized scalar curvature and the generalized normalized $\delta$-Casorati curvatures for submanifolds of statistical manifolds of quasi-constant curvature. For a statistical submanifold $M^n$, the Casorati curvatures of $M$ are
\[
\mathcal C=\frac1n\sum_{\alpha}\sum_{i,j}(h^{\alpha}_{ij})^2,\qquad \mathcal C^{*}=\frac1n\sum_{\alpha}\sum_{i,j}(h^{*\alpha}_{ij})^2,
\]
and for a subspace $L\subset T_pM$ of dimension $r$ with orthonormal basis $\{e_1,\dots,e_r\}$ we set 
$$\mathcal C(L)=\frac1r\sum_\alpha\sum_{i,j\le r}(h^{\alpha}_{ij})^2,$$and similarly $\mathcal C^{*}(L)$. The normalized scalar curvature is $\rho^{\nabla,\nabla^{*}}=2\tau^{\nabla,\nabla^{*}}/(n(n-1)).$ 

For $0<t<n(n-1)$ the generalized normalized $\delta$-Casorati curvature is
\[
\delta_{\mathcal C}(t;n-1)(p)=t\,\mathcal C(p)+A(t,n-1)\inf\{\mathcal C(L):L\subset T_pM \text{ a hyperplane}\},
\]
where $$A(t,n-1)=\dfrac{(n-1)(n+t)\,[n^2-n-t]}{n\,t}.$$ 
The dual $\delta^{*}_{\mathcal C}(t;n-1)$ is defined with $\mathcal C^{*}$ in place of $\mathcal C$. The corresponding versions for $t>n(n-1)$ use a supremum, and the normalized $\delta$-Casorati curvatures $\delta_{\mathcal C}(n-1)$ correspond to $t=n(n-1)/2$.

From \eqref{6.2.2}, the authors first obtain the general estimate
\[
2\tau^{\nabla,\nabla^{*}}\le n(n-1)a+2(n-1)b\|P^{T}\|^2+\frac n2(\mathcal C+\mathcal C^{*})+\frac{n^2}{2}\big[4\|H^{0}\|^2-\|H\|^2-\|H^{*}\|^2\big],
\]
with equality if and only if $h=-h^{*}$. Their main theorem is the following.

\begin{theorem}\cite{Ban21}\label{6.6.th}
Let $M^n$ be a statistical submanifold of a statistical manifold of quasi-constant curvature. Then for $0<t<n(n-1)$,
\[
\rho^{\nabla,\nabla^{*}}\ \le\ \frac{\delta_{\mathcal C}(t;n-1)+\delta^{*}_{\mathcal C}(t;n-1)}{n(n-1)}-\frac{n}{2(n-1)}\big(\|H\|^2+\|H^{*}\|^2\big)+\frac{\mathcal C+\mathcal C^{*}}{2(n-1)}+a+\frac{2b}{n}\|P^{T}\|^2.
\]
Equality holds if and only if $h^{\alpha}_{ij}=-h^{*\alpha}_{ij}$ for all $i,j$, and, with $h^{0}=\frac12(h+h^{*})$ and a suitable orthonormal basis, $h^{0\alpha}_{nn}=\frac{n(n-1)}{t}\,h^{0\alpha}_{11}=\dots=\frac{n(n-1)}{t}\,h^{0\alpha}_{n-1\,n-1}$.
\end{theorem}

The proof expresses the difference between the two sides as a quadratic form in $h^{0\alpha}_{ii}$ and minimizes it under the linear constraint $\sum_i h^{0\alpha}_{ii}=\mathrm{const}$, by Tripathi's lemma, as for statistical space forms. The authors also obtain a version with $\hat\delta_{\mathcal C}(t;n-1)$ for $t>n(n-1)$, and the normalized $\delta$-Casorati version obtained by taking $t=n(n-1)/2$. For $\xi=P$ tangent to $M$, one has $\|P^{T}\|^2=1$ and the last term becomes $2b/n$. For $P$ normal, $\|P^{T}\|=0$ and it disappears.

The same paper derives a Chen first-type inequality for $\kappa^{\nabla,\nabla^{*}}(\pi)-2\tau^{\nabla,\nabla^{*}}$ in the quasi-constant setting, under an additional algebraic condition on $h$ and $h^{*}$ for the plane $\pi$. It also constructs a non-trivial example, a minimal translation surface in $\mathbb R\times\mathbb H^2(-1)$ with a suitable dualistic structure. This surface is a statistical submanifold with $H=H^{*}=0$ of a statistical manifold of quasi-constant curvature, and it shows that the hypotheses are non-empty.

\section{Statistical submanifolds in quaternionic space forms}\label{S7}

\subsection{Quaternion K\"ahler-like statistical manifolds}\label{S7.1}

Let $\widetilde M$ be a manifold of dimension $4m$ with an almost quaternion structure $\Lambda$, that is, a rank $3$ subbundle of $\mathrm{End}(T\widetilde M)$ with a local basis $\{J_1,J_2,J_3\}$ satisfying $J_\alpha^2=-I$ and $J_\alpha J_{\alpha+1}=-J_{\alpha+1}J_\alpha=J_{\alpha+2}$, with indices mod $3$. A Riemannian metric $\tilde g$ is \emph{adapted} to $\Lambda$ if $\tilde g(J_\alpha X,J_\alpha Y)=\tilde g(X,Y)$. In the statistical setting one also needs the duals: $(\widetilde M,\Lambda,\tilde g)$ is an \emph{almost Hermite-like quaternion manifold} if there are tensor fields $J^{*}_\alpha$ with $\tilde g(J_\alpha X,Y)+\tilde g(X,J^{*}_\alpha Y)=0$, so that $(J^{*}_\alpha)^{*}=J_\alpha$. If the manifold also carries a statistical structure $(\widetilde\nabla,\tilde g)$, it is called an \emph{almost Hermite-like quaternion statistical manifold}. It is \emph{quaternion K\"ahler-like} if, for every local basis $\{J_\alpha\}$, there are local $1$-forms $\omega_1,\omega_2,\omega_3$ such that
\[
(\widetilde\nabla_XJ_\alpha)Y=\omega_{\alpha+2}(X)J_{\alpha+1}Y-\omega_{\alpha+1}(X)J_{\alpha+2}Y
\]
for all $X,Y$. This is the statistical analogue of a quaternion K\"ahler manifold. These notions were introduced by A.D.~V\^ilcu and G.E.~V\^ilcu, who also posed several open problems about submanifolds of such manifolds. Aquib \cite{Aquib19} was motivated by one of them, and the inequalities of this section answer that problem.

A quaternion K\"ahler-like statistical manifold is a \emph{quaternion K\"ahler-like statistical space form} $\widetilde M^{4m}(c)$ of quaternionic sectional curvature $c$ if its curvature tensor has the form
\begin{align}\label{7.1.1}
\widetilde R(X,Y)Z=\frac c4\Big\{&\tilde g(Y,Z)X-\tilde g(X,Z)Y\nonumber\\
&\hskip-.5in +\sum_{\alpha=1}^{3}\big[\tilde g(Z,J_\alpha Y)J_\alpha X-\tilde g(Z,J_\alpha X)J_\alpha Y+\tilde g(X,J_\alpha Y)J_\alpha Z-\tilde g(J_\alpha X,Y)J_\alpha Z\big]\Big\},
\end{align}
and $\widetilde R^{*}$ is given by the same formula with $J_\alpha$ replaced by $J^{*}_\alpha$. When $J^{*}_\alpha=-J_\alpha$, the tensor $\widetilde R$ reduces to the curvature tensor of a quaternionic space form.

\subsection{Totally real and Lagrangian statistical submanifolds}\label{S7.2}

Let $M^n$ be a statistical submanifold of $\widetilde M^{4m}(c)$. It is \emph{totally real} if $J_\alpha(T_pM)\subset T^{\perp}_pM$ for $\alpha=1,2,3$ and all $p\in M$. Since $T_pM$ and its three images $J_\alpha T_pM$ are mutually orthogonal, the dimension satisfies $n\le m$. A totally real submanifold of the largest possible dimension $n=m$ is called \emph{Lagrangian}. For such submanifolds all the $J$-dependent terms of \eqref{7.1.1} drop out, because $\tilde g(Z, J_\alpha Y)=0$ for tangent vectors $Y, Z$. The relation $\tilde g(J^{*}_\alpha X,Y)=-\tilde g(X,J_\alpha Y)$ shows that the same happens for $\widetilde R^{*}$. This gives the following observation, which explains the form of all the results below.

\begin{proposition}\label{7.2.p}
Let $M^n$ be a totally real statistical submanifold of $\widetilde M^{4m}(c)$. For orthonormal $X,Y\in T_pM$, we have
\[
\tilde g(\widetilde R(X,Y)Y,X)=\tilde g(\widetilde R^{*}(X,Y)Y,X)=\frac c4 .
\]
\end{proposition}

By Proposition~\ref{7.2.p}, the Gauss equations \eqref{6.2.1}--\eqref{6.2.3}, which only use the ambient curvature on tangent planes of $M$, hold for totally real submanifolds of $\widetilde M^{4m}(c)$ with $a=c/4$ and $b=0$. In other words, a totally real submanifold of $\widetilde M^{4m}(c)$ behaves, as far as the Gauss equation is concerned, like a submanifold of a statistical manifold of constant curvature $c/4$. The following consequences of the Gauss equation therefore hold, with the ambient Levi-Civita quantities $\widetilde K_0$ and $\widetilde\tau_0$ kept explicit as in Section~\ref{S6}.

\subsection{Inequalities for totally real submanifolds}\label{S7.3}

Aquib \cite{Aquib19} initiated the study of submanifolds of quaternion K\"ahler-like statistical space forms. He obtained curvature properties of such submanifolds, and he proved Chen-type inequalities for totally real statistical submanifolds, among them a Chen--Ricci inequality and Chen's first inequality. The proofs are the statistical versions of the classical ones, and they are Gauss-equation computations of the kind described in Sections~\ref{S5.2} and \ref{S6.2}. 

By Proposition~\ref{7.2.p} the same computations give the following results, which are Theorems~\ref{6.3.th}, \ref{6.5.th} and \ref{6.5.th2} for $a=c/4$, $b=0$.

\begin{theorem}\label{7.3.th}
Let $M^n$ be a totally real statistical submanifold of a quaternion K\"ahler-like statistical space form $\widetilde M^{4m}(c)$.
\begin{enumerate}[label=\textup{(\roman*)}]
\item For every unit vector $X\in T_pM$,
\[
\mathrm{Ric}^{\nabla,\nabla^{*}}(X)\ \ge\ 2\,\mathrm{Ric}^{0}(X)+\frac{(n-1)c}{4}-2\sum_{i=2}^{n}\widetilde K_0(X\wedge e_i)-\frac{n^{2}}{8}\big(\|H\|^2+\|H^{*}\|^2\big),
\]
with equality if and only if $h(X,X)=\frac n2H$, $h^{*}(X,X)=\frac n2H^{*}$ and $h(X,Y)=h^{*}(X,Y)=0$ for $Y\perp X$.
\item If $n\ge3$, then for every plane section $\pi\subset T_pM$,
\[
\tau_0-K_0(\pi)\ \le\ \tau-K(\pi)-\frac{(n-2)(n+1)}{8}\,c+\frac{n^{2}(n-2)}{4(n-1)}\big(\|H\|^2+\|H^{*}\|^2\big)+2\big(\widetilde\tau_0-\widetilde K_0(\pi)\big).
\]
\item If $n\ge4$, then for mutually orthogonal plane sections $\pi_1,\pi_2\subset T_pM$,
\begin{align*}
\tau_0-K_0(\pi_1)-K_0(\pi_2)\ \le\ &\tau-K(\pi_1)-K(\pi_2)-\frac{n^{2}-n-4}{8}\,c+\frac{n^{2}(n-3)}{4(n-2)}\big(\|H\|^2+\|H^{*}\|^2\big)\\
&+2\big(\widetilde\tau_0-\widetilde K_0(\pi_1)-\widetilde K_0(\pi_2)\big).
\end{align*}
\end{enumerate}
The equality cases are those of Theorems~\ref{6.3.th}, \ref{6.5.th} and \ref{6.5.th2}.
\end{theorem}

Here, the curvatures $K,\tau$ are of Hessian type as in \eqref{5.2.2}, and $K_0,\tau_0$ refer to the Levi-Civita connection of $M$. Part~(ii) is of the same type as Chen's first inequality for totally real submanifolds of complex and quaternionic space forms.

\begin{remark}
For quaternion K\"ahler-like statistical manifolds, Lone and Lone studied the Chen first inequality and the invariant $\delta(2,2)$ for holomorphic and real submanifolds, and they showed that Lagrangian submanifolds attaining equality are minimal. The results of this subsection are in the same spirit but are stated here only for totally real submanifolds, where the $J$-terms vanish.
\end{remark}

\subsection{Lagrangian submanifolds and generalized Chen invariants $\delta(n_1,\dots,n_k)$}\label{S7.4}

M. Kouamou \cite{Kou22} proved Chen-type inequalities for Lagrangian submanifolds of statistical quaternionic space forms. His main result is a first Chen-type inequality that involves the general $\delta$-invariants $\delta(n_1,\dots,n_k)$, rather than only $\delta(2)$ and $\delta(2,2)$. The proof combines the Gauss equation, which for Lagrangian submanifolds takes the simple form of Proposition~\ref{7.2.p}, with the algebraic lemma of Section~\ref{S5.6}. We illustrate the general principle in the form given by this argument. Let $n_1,\dots,n_k$ be as in Section~\ref{S5.6} and let $L_1,\dots,L_k\subset T_pM$ be mutually orthogonal subspaces with $\dim L_j=n_j$. The computation of Theorem~\ref{5.6.th}, with $\widetilde K_0$ kept explicit, gives for a totally real submanifold of $\widetilde M^{4m}(c)$
\begin{align*}
\tau-\sum_{j=1}^{k}\tau(L_j)\ \ge\ &\tau_0-\sum_{j=1}^{k}\tau_0(L_j)+\Big[n(n-1)-\sum_{j=1}^{k}n_j(n_j-1)\Big]\frac c8\\
&-\frac{n^{2}\big(n+k-\sum_jn_j-1\big)}{4\big(n+k-\sum_jn_j\big)}\big(\|H\|^2+\|H^{*}\|^2\big)-2\Big(\widetilde\tau_0-\sum_{j=1}^{k}\widetilde\tau_0(L_j)\Big),
\end{align*}
where $\widetilde\tau_0(L_j)$ is the sum of the ambient Levi-Civita sectional curvatures $\widetilde K_0$ over the planes of an orthonormal basis of $L_j$. The two Chen-type inequalities of Theorem~\ref{7.3.th} are the cases $(k;n_1)=(1;2)$ and $(k;n_1,n_2)=(2;2,2)$. In the classical Riemannian setting the Lagrangian case of this theory is the subject of the work of Chen, Dillen, Verstraelen and Vrancken, where improved inequalities are obtained by exploiting the fact that the cubic form of a Lagrangian submanifold is totally symmetric. A statistical analogue of those improvements is not yet available for quaternionic ambient spaces.

\section{Submanifold theory in holomorphic statistical manifolds}\label{S8}

Statistical manifolds are more familiar to geometers than is often realized, because they have appeared under other names in several branches of differential geometry, notably in affine differential geometry, in the submanifold theory of hypersurfaces with a relative normalization, and in Hessian geometry. It is therefore natural to try to build a submanifold theory for them. Furuhata and Hasegawa \cite{FH16} developed such a theory for submanifolds of holomorphic statistical manifolds. Their aim is not information geometry itself but the extension to this setting of classical results on CR-submanifolds of K\"ahler manifolds, in the sense of Bejancu and Chen. This section summarizes their approach and the basic notions it introduced, which underlie much of the later work on statistical submanifolds with complex structure.

\subsection{Holomorphic statistical manifolds}\label{S8.1}

Let $(\widetilde M,J,\tilde g)$ be a K\"ahler manifold, and let $\omega(X,Y)=\tilde g(X,JY)$ be its fundamental $2$-form. A statistical structure $(\widetilde\nabla,\tilde g)$ on $\widetilde M$ makes $(\widetilde M,\widetilde\nabla,\tilde g,J)$ a \emph{holomorphic statistical manifold} (Kurose) if $\widetilde\nabla\omega=0$ \cite{FH16}. We recall some of the basic consequences of this definition.
\begin{itemize}
\item $\tilde g(X,JY)=-\tilde g(JX,Y)$, since $\omega$ is skew-symmetric.
\item The parallelism of $\omega$ means that $J$ intertwines the dual connections:
\begin{equation}\label{8.1.1}
\widetilde\nabla_X(JY)=J\widetilde\nabla^{*}_XY,\qquad \widetilde\nabla^{*}_X(JY)=J\widetilde\nabla_XY .
\end{equation}
\item If $\widetilde\nabla$ is flat, then $(\widetilde M,\widetilde\nabla,\tilde g,J)$ is a special K\"ahler manifold.
\end{itemize}
The curvature condition is formulated with the statistical curvature tensor $\widetilde S=\frac12(\widetilde R+\widetilde R^{*})$. A holomorphic statistical manifold has \emph{constant holomorphic sectional curvature} $c$ if
\begin{equation}\label{8.1.2}
\widetilde S(X,Y)Z=\frac c4\big\{\tilde g(Y,Z)X-\tilde g(X,Z)Y+\tilde g(JY,Z)JX-\tilde g(JX,Z)JY+2\tilde g(X,JY)JZ\big\},
\end{equation}
as in Section~\ref{S3}. Furuhata's construction \cite{Fur09} gives many examples. If $(\widetilde M,\tilde g,J)$ is K\"ahler, then $\widetilde\nabla=\widetilde\nabla^{\circ}+K$ is a holomorphic statistical structure for every $(1,2)$-tensor field $K$ with
\[
K(X,Y)=K(Y,X),\qquad \tilde g(K(X,Y),Z)=\tilde g(Y,K(X,Z)),\qquad K(X,JY)+JK(X,Y)=0.
\]

\subsection{Fundamental equations}\label{S8.2}

Let $M$ be a statistical submanifold of a holomorphic statistical manifold $\widetilde M^{2m}$. We write $h,h^{*}$ for the second fundamental forms, $A_V,A^{*}_V$ for the shape operators, so that $\tilde g(h(X,Y),V)=g(A^{*}_VX,Y)$ and $\tilde g(h^{*}(X,Y),V)=g(A_VX,Y)$, as in Section~\ref{S3.2}. The Gauss equation is \eqref{5.2.1}. For a tangent vector $X$ and a normal vector $V$ we decompose
\[
JX=PX+FX,\qquad JV=tV+fV,
\]
into tangential and normal parts. Then $P$ is an endomorphism of $TM$, $F$ is a $T^{\perp}M$-valued $1$-form on $TM$, $t$ is a $TM$-valued $1$-form on $T^{\perp}M$, and $f$ is an endomorphism of $T^{\perp}M$. Applying \eqref{8.1.1} to the Gauss and Weingarten formulas and comparing tangential and normal parts yields the Codazzi- and Ricci-type equations of $M$ in terms of $P,F,t,f$. In every one of them the connection $\nabla$ is exchanged with $\nabla^{*}$ on the other side of $J$, because of \eqref{8.1.1}. We refer to \cite{FH16} for the complete list.

\subsection{Types of submanifolds}\label{S8.3}

By analogy with the K\"ahler case, a statistical submanifold $M$ of $\widetilde M$ is called
\begin{itemize}
\item \emph{holomorphic} if $F=0$, that is, $J(T_pM)=T_pM$;
\item \emph{totally real} if $P=0$, that is, $J(T_pM)\subset T^{\perp}_pM$, and \emph{Lagrangian} if moreover $f=0$, that is, $J(T_pM)=T^{\perp}_pM$;
\item a \emph{CR-statistical submanifold} if there is a differentiable distribution $D$ on $M$ with $JD=D$ whose orthogonal complement $D^{\perp}\subset TM$ is totally real, that is, $JD^{\perp}\subset T^{\perp}M$. CR-submanifolds are characterized by $FP=0$. It is \emph{generic} if $JD^{\perp}=T^{\perp}M$, which is the condition $f=0$, and \emph{proper} if both $D$ and $D^{\perp}$ are non-zero.
\end{itemize}
For the first of these types the geometry is particularly rigid. By \eqref{8.1.1} one has $h(X,JY)=Jh^{*}(X,Y)$ and $h^{*}(X,JY)=Jh(X,Y)$ for every holomorphic submanifold, and these relations give $h(JX,JX)=-h(X,X)$ and similarly for $h^{*}$. Hence the following holds.

\begin{proposition}\label{8.3.p}
A holomorphic statistical submanifold of a holomorphic statistical manifold is doubly minimal, that is, $H=0$ and $H^{*}=0$.
\end{proposition}

\begin{proof}
For a holomorphic submanifold $JY$ is tangent, and comparing the normal components of $\widetilde\nabla_X(JY)=J\widetilde\nabla^{*}_XY$ gives $h(X,JY)=Jh^{*}(X,Y)$. In the same way $h^{*}(X,JY)=Jh(X,Y)$. Choose an orthonormal frame $\{e_i,Je_i\}_{i=1}^{n/2}$. Then
\[
h(Je_i,Je_i)=Jh^{*}(Je_i,e_i)=Jh^{*}(e_i,Je_i)=J\,Jh(e_i,e_i)=-h(e_i,e_i),
\]
so $h(e_i,e_i)+h(Je_i,Je_i)=0$ for every $i$, and $H=0$. The same computation for $h^{*}$ shows $H^{*}=0$.
\end{proof}

\subsection{CR-statistical submanifolds and CR-products}\label{S8.4}

For a CR-statistical submanifold $M$ with holomorphic distribution $D$ and totally real distribution $D^{\perp}$, Furuhata and Hasegawa \cite{FH16} define the notion of \emph{mixed totally geodesic}, namely, $h(X,Y)=0$ for all $X\in D$ and $Y\in D^{\perp}$ with respect to $\nabla$, and $h^{*}(X,Y)=0$ with respect to $\nabla^{*}$. They obtain statistical versions of several theorems of the classical theory of CR-submanifolds in K\"ahler manifolds. We mention three of these.
\begin{enumerate}[label=\textup{(\arabic*)}]
\item \textbf{Integrability.} If $D$ is involutive, then $h(JX,Y)=h(JY,X)$ for all $X,Y\in D$.
\item \textbf{Totally geodesic leaves.} If $M$ is mixed totally geodesic with respect to both $\nabla$ and $\nabla^{*}$, then each leaf of $D^{\perp}$ is totally geodesic in $M$ with respect to both connections. If $M$ is $D$-totally geodesic with respect to both $\nabla$ and $\nabla^{*}$, then $D$ is completely integrable, and each of its leaves is totally geodesic in $M$ with respect to both connections.
\item \textbf{Lagrangian submanifolds.} A Lagrangian submanifold of a holomorphic statistical manifold of constant holomorphic sectional curvature has constant sectional curvature if its statistical shape operator and the dual shape operator commute.
\end{enumerate}
In the classical theory, a CR-submanifold is a \emph{CR-product} if it is locally a Riemannian product of a holomorphic submanifold $M^{T}$ and a totally real submanifold $M^{\perp}$. Furuhata and Hasegawa define a CR-statistical submanifold to be a CR-product if it is a CR-product as a CR-submanifold of the underlying K\"ahler manifold. Statements (1) and (2) above yield characterizations of CR-products by shape-operator conditions. For example, if $A_{FZ}X=A^{*}_{FZ}X=0$ for all $X\in D$ and $Z\in D^{\perp}$, then $M$ is mixed totally geodesic and $D$-totally geodesic with respect to both connections, and hence a CR-product. Later work has built on this foundation, for instance by studying umbilical CR-statistical submanifolds and by establishing Chen--Ricci type inequalities for CR-statistical submanifolds of holomorphic statistical manifolds of constant holomorphic sectional curvature.

\section{Statistical submanifolds in K\"ahler-like statistical manifolds}\label{S9}

\subsection{K\"ahler-like statistical manifolds}\label{S9.1}

K\"ahler-like statistical manifolds were introduced by Takano as a statistical analogue of K\"ahler manifolds in which the almost complex structure is parallel for $\widetilde\nabla$ but is no longer compatible with $\tilde g$ in the K\"ahler sense. Let $(\widetilde M,\tilde g)$ be a (semi-)Riemannian manifold with an almost complex structure $J$ and let $J^{*}$ be a $(1,1)$-tensor field with
\begin{equation}\label{9.1.1}
\tilde g(JX,Y)+\tilde g(X,J^{*}Y)=0.
\end{equation}
Then $(J^{*})^{*}=J$, $(J^{*})^2=-I$ and $\tilde g(JX,J^{*}Y)=\tilde g(X,Y)$, and $(\widetilde M,\tilde g,J)$ is called an \emph{almost Hermite-like manifold}. If, moreover, $(\widetilde\nabla,\tilde g)$ is a statistical structure with $\widetilde\nabla J=0$, then $(\widetilde M,\tilde g,\widetilde\nabla,J)$ is a \emph{K\"ahler-like statistical manifold} \cite{aho}. Differentiating \eqref{9.1.1} along $\widetilde\nabla$ and $\widetilde\nabla^{*}$ gives
\[
\tilde g\big((\widetilde\nabla_XJ)Y,Z\big)+\tilde g\big(Y,(\widetilde\nabla^{*}_XJ^{*})Z\big)=0,
\]
so $J^{*}$ is parallel for the dual connection $\widetilde\nabla^{*}$. When $J^{*}=J$ and $\widetilde\nabla$ is the Levi-Civita connection, one recovers an ordinary K\"ahler manifold.

\begin{example}\cite{aho}
On $\mathbb R^{2n}_n$ with coordinates $(x_1,\dots,x_n,y_1,\dots,y_n)$, let
\[
J=\begin{pmatrix}0&\delta_{ij}\\-\delta_{ij}&0\end{pmatrix},\qquad
\tilde g=\begin{pmatrix}2\delta_{ij}&0\\0&-\delta_{ij}\end{pmatrix},
\]
and let $\widetilde\nabla$ be the flat affine connection. Then $(\mathbb R^{2n}_n,\widetilde\nabla,\tilde g,J)$ is a K\"ahler-like statistical manifold. The conjugate connection is flat as well, and $J^{*}=\frac12\begin{pmatrix}0&-\delta_{ij}\\4\delta_{ij}&0\end{pmatrix}$.
\end{example}

Takano singled out the curvature condition that plays the role of constant holomorphic sectional curvature $c$ in this setting: the curvature tensor $\widetilde R$ of $\widetilde\nabla$ is a constant multiple $c/4$ of an expression made of $\tilde g$, $J$ and $J^{*}$, and the curvature tensor of $\widetilde\nabla^{*}$ is obtained by replacing $J$ with $J^{*}$. A K\"ahler manifold satisfying this condition is a complex space form \cite{aho}. We refer to this curvature condition as \emph{Takano's condition}. In what follows only one of its features matters: the part of the formula which does not involve $J$ or $J^{*}$ is $\frac c4\{\tilde g(Y,Z)X-\tilde g(X,Z)Y\}$, and every other term contains a factor $\tilde g(JU,V)$ or $\tilde g(J^{*}U,V)$.

\subsection{Chen inequalities in K\"ahler-like statistical manifolds}\label{S9.2}

Aytimur, Kon, A.~Mihai, \"Ozg\"ur and Takano \cite{aho} proved, for statistical submanifolds of K\"ahler-like statistical manifolds satisfying Takano's condition, a Chen first inequality and a Chen inequality for the invariant $\delta(2,2)$. They treat holomorphic and totally real submanifolds separately, because the $J$-terms contribute in the first case and vanish in the second. For totally real submanifolds $M$ (that is, $J(T_pM)\subset T^{\perp}_pM$), the relation \eqref{9.1.1} gives $\tilde g(J^{*}X,Y)=-\tilde g(X,JY)=0$ for tangent $X,Y$, so all the terms of Takano's condition containing $J$ or $J^{*}$ vanish on tangent vectors.

\begin{proposition}\label{9.2.p}
Let $M^n$ be a totally real statistical submanifold of a K\"ahler-like statistical manifold satisfying Takano's condition with constant $c$. For orthonormal $X,Y\in T_pM$,
\[
\tilde g(\widetilde R(X,Y)Y,X)=\tilde g(\widetilde R^{*}(X,Y)Y,X)=\frac c4 .
\]
\end{proposition}

Consequently, as in Section~\ref{S7.2}, the Gauss equations \eqref{6.2.1}--\eqref{6.2.3} hold for $M$ with $a=c/4$ and $b=0$, and the inequalities of Theorem~\ref{7.3.th} hold for totally real submanifolds of such ambient manifolds, with the same constants and the same equality cases. This is the totally real case of the results of \cite{aho}. For holomorphic submanifolds the $J$-terms do not vanish, and one obtains inequalities of the same type with additional terms built from $\tilde g(e_i,J e_j)$, as in the Riemannian K\"ahler case.

\subsection{Totally real and Lagrangian submanifolds of holomorphic statistical \\manifolds}\label{S9.3}

Siddiqui and Shahid \cite{aliya18} studied totally real and Lagrangian statistical submanifolds of holomorphic statistical manifolds (Section~\ref{S8}). They first established fundamental properties of such submanifolds, then proved a generalized Wintgen inequality for Lagrangian statistical submanifolds of a holomorphic statistical manifold of constant holomorphic sectional curvature, and finally gave geometric consequences of the inequality. The paper also gives several examples of holomorphic statistical manifolds, built from a K\"ahler manifold by Furuhata's lemma (Section~\ref{S8.1}), on which these submanifolds live.

For Lagrangian submanifolds the second fundamental forms have a strong symmetry. Let $M^n$ be Lagrangian in a $2n$-dimensional holomorphic statistical manifold, and let $\{e_1,\dots,e_n,Je_1,\dots,Je_n\}$ be an adapted orthonormal frame. Write $h^k_{ij}=\tilde g(h(e_i,e_j),Je_k)$ and $h^{*k}_{ij}=\tilde g(h^{*}(e_i,e_j),Je_k)$.

\begin{proposition}\cite{FH16}\label{9.3.p}
For a Lagrangian statistical submanifold, $A_{JX}Y=A_{JY}X$ and $A^{*}_{JX}Y=A^{*}_{JY}X$ for all tangent $X,Y$. Consequently $h^k_{ij}=h^j_{ik}=h^i_{kj}$ and $h^{*k}_{ij}=h^{*j}_{ik}=h^{*i}_{kj}$, so that both cubic forms are totally symmetric.
\end{proposition}

Indeed, with $X=e_i$, $Y=e_k$, the relation $\tilde g(h(X,Y),V)=g(A^{*}_VX,Y)$ gives $h^k_{ij}=g(A^{*}_{Je_k}e_i,e_j)=g(A^{*}_{Je_i}e_k,e_j)=h^i_{kj}$, and the claim follows from the symmetry of $h$ in its arguments. When the holomorphic sectional curvature is $4\tilde c$, the statistical curvature tensor $\widetilde S$ equals $\tilde c\{\tilde g(Y,Z)X-\tilde g(X,Z)Y\}$ on tangent vectors to a Lagrangian submanifold, because the $J$-terms of \eqref{8.1.2} vanish there. Therefore \eqref{6.2.2} holds with $a=\tilde c$ and $b=0$, that is,
\begin{multline}\label{9.3.1}
2\tau^{\nabla,\nabla^{*}}=n(n-1)\tilde c\\
+\sum_{k=1}^{n}\sum_{i<j}\big(h^k_{ii}h^{*k}_{jj}+h^{*k}_{ii}h^{k}_{jj}-2h^k_{ij}h^{*k}_{ij}\big),
\end{multline}
and \eqref{9.3.1} is the identity from which the Wintgen-type and Oprea-type inequalities for Lagrangian submanifolds are obtained.

\subsection{Oprea and Chen invariants for Lagrangian submanifolds}\label{S9.4}

Jiang, Cai and Zhang \cite{Jiang23} extended three optimal inequalities for Lagrangian submanifolds of complex space forms, due to Oprea and to Chen and Dillen, to Lagrangian submanifolds of holomorphic statistical manifolds of constant holomorphic sectional curvature. We state their results. Throughout, $\widetilde M^{2n}$ has constant holomorphic sectional curvature $4\tilde c$ in the sense that $\widetilde S(X,Y)Z=\tilde c\{\tilde g(Y,Z)X-\tilde g(X,Z)Y+\tilde g(JY,Z)JX-\tilde g(JX,Z)JY-2\tilde g(JX,Y)JZ\}$, so $4\tilde c$ corresponds to $c$ of \eqref{8.1.2} and $\tilde c$ is the common value of $\widetilde S$ on the tangent planes of $M$.

\emph{Oprea invariants.} For an $l$-dimensional subspace $L\subset T_pM$ ($2\le l\le n$) with unit $X\in L$ and orthonormal basis $e_1=X,e_2,\dots,e_l$ of $L$, put
\[
\mathrm{Ric}_L(X)=\sum_{i=2}^{l}g\big(S(X,e_i)e_i,X\big),\qquad
\mathrm{Ric}^{0}_L(X)=\sum_{i=2}^{l}g\big(R^{0}(X,e_i)e_i,X\big),
\]
and define
\[
\delta_l=\tau-\frac1{l-1}\min_{L,X}\mathrm{Ric}_L(X),\qquad
\delta^{0}_l=\tau_0-\frac1{l-1}\min_{L,X}\mathrm{Ric}^{0}_L(X),
\]
where $\tau$ and $\tau_0$ are the scalar curvatures of $S$ and of the Levi-Civita connection, and the minima run over all $L$ and all unit $X\in L$. Let $\tilde a=\max\widetilde K_0(\pi)$ and $\tilde b=\min\widetilde K_0(\pi)$ over the tangent planes $\pi\subset T_pM$, where $\widetilde K_0$ is the sectional curvature of the ambient Levi-Civita connection.

\begin{theorem}\cite{Jiang23}\label{9.4.th}
Let $M^n$ be a Lagrangian submanifold of a holomorphic statistical manifold $\widetilde M^{2n}$ of constant holomorphic sectional curvature $4\tilde c$.
\begin{enumerate}[label=\textup{(\roman*)}]
\item For $l\in\{2,\dots,n-1\}$,
\[
4\delta^{0}_l-2\delta_l\ \le\ 2n(n-1)\tilde a-4\tilde b-(n+1)(n-2)\tilde c+\alpha(l)\big(\|H\|^2+\|H^{*}\|^2\big),
\]
where $\alpha(l)=\dfrac{n^2(9nl-14l-10n+16)}{2(9nl+13l-10n-14)}$.
\item For $l=n\ge3$,
\[
4\delta^{0}_n-2\delta_n\ \le\ 2n(n-1)\tilde a-4\tilde b-(n+1)(n-2)\tilde c+\frac{(3n-1)(n-2)n^2}{2(3n+5)(n-1)}\big(\|H\|^2+\|H^{*}\|^2\big).
\]
\end{enumerate}
\end{theorem}

If $\widetilde\nabla=\widetilde\nabla^{*}=\widetilde\nabla^{0}$, then $\tilde a=\tilde b=\tilde c$, $H=H^{*}=H^{0}$ and $\delta_l=\delta^0_l$, and (i) with $l=2$ and (ii) become Oprea's inequalities for Lagrangian submanifolds of complex space forms. The proofs use Oprea's optimization method: after the Gauss equations \eqref{9.3.1} and its Levi-Civita analogue, the difference of the two sides is expressed through quadratic forms in $h^k_{ii}$ and $h^{*k}_{ii}$, which are maximized under the linear constraint $\sum_ih^k_{ii}=\text{const}$.

\emph{Chen invariants.} For $(n_1,\dots,n_k)\in S(n)$ as in Section~\ref{S5.6}, let $\delta(n_1,\dots,n_k)=\tau-\inf\sum_j\tau(L_j)$ and let $\delta^0(n_1,\dots,n_k)$ be the same quantity for the Levi-Civita connection. Put $N=\sum_jn_j$ and
\[
\Omega=\frac{n^2\big(n-N+3k-1-6\sum_{j}\frac1{2+n_j}\big)}{4\big(n-N+3k+2-6\sum_{j}\frac1{2+n_j}\big)} .
\]

\begin{theorem}\cite{Jiang23}\label{9.4.th2}
Let $M^n$ be a Lagrangian submanifold of a holomorphic statistical manifold $\widetilde M^{2n}$ of constant holomorphic sectional curvature $4\tilde c$, and put $a=\max\widetilde K_0(e_A\wedge e_B)$, $b=\min\widetilde K_0(e_A\wedge e_B)$ over tangent planes. Then
\begin{align*}
2\delta^{0}(n_1,\dots,n_k)\ \le\ &\delta(n_1,\dots,n_k)+\Big[n(n-1)a-\sum_{j=1}^{k}n_j(n_j-1)b\Big]\\
&-\frac{\tilde c}{2}\Big[n(n-1)-\sum_{j=1}^{k}n_j(n_j-1)\Big]+\Omega\big(\|H\|^2+\|H^{*}\|^2\big).
\end{align*}
Equality holds at $x\in M$ if and only if, for a suitable orthonormal basis, $\sum_{\alpha_j}h^{\gamma_i}_{\alpha_j\alpha_j}=3h^{\gamma_i}_{rr}=0$, $\sum_{\alpha_j}h^{*\gamma_i}_{\alpha_j\alpha_j}=3h^{*\gamma_i}_{rr}=0$, $h^t_{tt}=(2+n_i)h^t_{\alpha_i\alpha_i}=3h^t_{rr}$, $h^{*t}_{tt}=(2+n_i)h^{*t}_{\alpha_i\alpha_i}=3h^{*t}_{rr}$, and the remaining mixed components of $h$ and $h^{*}$ listed in \cite{Jiang23} vanish, with the index ranges $\alpha_j\in\Delta_j$ and $r,s,t\in\Delta_{k+1}$ determined by the subspaces $L_j$.
\end{theorem}

Here $\Delta_j$ is the set of indices of an adapted orthonormal basis belonging to $L_j$, and $\Delta_{k+1}$ is the set of the remaining indices. When $\widetilde\nabla=\widetilde\nabla^{*}=\widetilde\nabla^{0}$ the inequality reduces to the Chen--Dillen inequality for Lagrangian submanifolds of complex space forms. In contrast with the inequality of Theorem~\ref{5.6.th} in the Hessian setting, the coefficient here is the one improved for Lagrangian submanifolds, because the cubic form is totally symmetric (Proposition~\ref{9.3.p}).

\section{Statistical submanifolds in statistical para-K\"ahler \\space forms}\label{S10}

\subsection{Almost product structures on statistical manifolds}\label{S10.1}

An \emph{almost product structure} on a manifold $M$ is a $(1,1)$-tensor field $P\neq\pm\mathrm{Id}$ with $P^2=\mathrm{Id}$. If the two eigenbundles of $P$ for the eigenvalues $\pm1$ have the same rank, then $P$ is \emph{almost para-complex}. Together with a semi-Riemannian metric $g$ with
\[
g(PX,PY)=-g(X,Y),
\]
this defines an \emph{almost para-Hermitian} structure; the metric is then neutral, and if $\nabla P=0$ for the Levi-Civita connection, $(M,P,g)$ is a para-K\"ahler manifold. Statistical manifolds with such structures have been investigated by V\^ilcu \cite{vilcu1}. For a semi-Riemannian manifold with an almost product structure $P$, let $P^{*}$ be the tensor field with
\begin{equation}\label{10.1.1}
g(PE,F)+g(E,P^{*}F)=0 .
\end{equation}
The triple $(M,P,g)$ is then an \emph{almost para-Hermitian-like manifold}. If $P^{*}=P$, then \eqref{10.1.1} reduces to the para-Hermitian condition. One checks that $P^{*}$ is again an almost product structure, that $(P^{*})^{*}=P$, and that $g(PE,P^{*}F)=-g(E,F)$.

\begin{definition}\cite{vilcu1}
Let $(M,P,g)$ be an almost para-Hermitian-like manifold and $(\nabla,g)$ a statistical structure on $M$. If $\nabla P=0$, then $(M,\nabla,P,g)$ is a \emph{para-K\"ahler-like statistical manifold}.
\end{definition}

Differentiating \eqref{10.1.1}, one finds that $P$ is parallel for $\nabla$ if and only if $P^{*}$ is parallel for the dual connection $\nabla^{*}$. Hence $(M,\nabla,P,g)$ is para-K\"ahler-like if and only if $(M,\nabla^{*},P^{*},g)$ is. In the particular case $P=P^{*}$ and $\nabla=\nabla^{0}$, we recover para-K\"ahler manifolds. These notions are the para-complex analogues of the K\"ahler-like manifolds of Section~\ref{S9.1}, with $J^2=-I$ replaced by $P^2=\mathrm{Id}$.

\subsection{Statistical para-K\"ahler space forms}\label{S10.2}

A para-K\"ahler-like statistical manifold $(M,\nabla,P,g)$ is a \emph{statistical manifold of type para-K\"ahler space form} if the curvature tensor of $\nabla$ satisfies, for a real constant $c$,
\begin{align}\label{10.2.1}
R(E,F)G=\frac c4\Big\{&g(F,G)E-g(E,G)F+g(PF,G)PE-g(PE,G)PF\nonumber\\
&+\big[g(E,PF)-g(PE,F)\big]PG\Big\}.
\end{align}
The curvature tensor $R^{*}$ of the dual connection is obtained by replacing $P$ with $P^{*}$. If $(M,P,g)$ is a para-K\"ahler manifold satisfying \eqref{10.2.1}, then it has constant para-holomorphic sectional curvature, that is, it is a para-K\"ahler space form. The following theorem relates these spaces to Hessian geometry.

\begin{theorem}\cite{vilcu1}\label{10.2.th}
Let $(M,\nabla,P,g)$ be a para-K\"ahler-like statistical manifold of dimension $n\ne2$. If $(\nabla,g)$ has constant curvature $k$ in Kurose's sense, that is, $R(E,F)G=k\{g(F,G)E-g(E,G)F\}$, then $k=0$ and $(\nabla,g)$ is a Hessian structure.
\end{theorem}

The proof is short. Since $P$ is $\nabla$-parallel, $R(E,F)PG=PR(E,F)G$, and substituting the constant-curvature expression for $R$ gives, after taking a trace and using \eqref{10.1.1}, that $g(PE,G')=g(E,PG')$ and $(\mathrm{trace}\,P)\,g-n\,g(P\cdot,\cdot)=0$. This forces $P=\pm\mathrm{Id}$ if $k\ne0$, which is excluded. Thus a para-K\"ahler-like statistical manifold of dimension $n\neq2$ can be of constant curvature in Kurose's sense only if it is flat.

\subsection{Examples}\label{S10.3}

V\^ilcu \cite{vilcu1} gave the following examples.
\begin{enumerate}[label=\textup{(\arabic*)}]
\item On $\mathbb R^{2n}$ with canonical coordinates $(x_i,y_i)$ and the flat connection, put $g=\sum_i\epsilon_i(k\,dx_i^2-dy_i^2)$, $\epsilon_i=\pm1$, $k\neq0$, and $P\partial_{x_i}=\partial_{y_i}$, $P\partial_{y_i}=\partial_{x_i}$. This is a flat para-K\"ahler-like statistical manifold with flat conjugate connection and $P^{*}\partial_{x_i}=k\partial_{y_i}$, $P^{*}\partial_{y_i}=\frac1k\partial_{x_i}$.
\item On $\{y_i\ne0\}\subset\mathbb R^{2n}$, with $g=\sum_i\frac{\epsilon_i}{y_i^2}(k\,dx_i^2-l\,dy_i^2)$ and $k+l\neq0$, a suitable connection and the same $P$ give a para-K\"ahler-like statistical manifold, of arbitrary signature, unlike para-K\"ahler manifolds, which always have neutral signature.
\item Let $M$ be an exponential family $p(x;\xi)=\exp[C(x)+\sum_i\xi^iF_i(x)-\psi(\xi)]$, with the Fisher metric $g_{ij}=\partial_i\partial_j\psi$. For constants $a^j_i$ with $a^k_ia^j_k=\delta^j_i$ define $P^{(1)}$ and $P^{(-1)}$ as in \cite{vilcu1}. Then $(M,\nabla^{(\pm1)},P^{(\pm1)},g)$ are para-K\"ahler-like statistical manifolds. Hence the statistical manifolds of the normal, Poisson, multinomial, multivariate normal, Dirichlet and von Mises--Fisher distributions are para-K\"ahler-like for $\alpha=\pm1$.
\item If $(M,\nabla,P,g)$ is almost para-Hermitian-like with a statistical structure, then the tangent bundle $TM$ with the Sasaki metric carries a statistical structure and an almost product structure $P'$, and it is para-K\"ahler-like if and only if $(M,\nabla,P,g)$ is flat and para-K\"ahler-like.
\end{enumerate}

\subsection{Statistical submersions}\label{S10.4}

The second main subject of \cite{vilcu1} is statistical submersions compatible with the product structure. A \emph{statistical submersion} is a semi-Riemannian submersion $\pi:M\to M'$ with $\pi_*(\nabla_XY)=\nabla'_{X'}Y'$ for basic fields; it is a \emph{para-K\"ahler-like statistical submersion} if it is para-holomorphic ($\pi_*P=P'\pi_*$) and $M$ is para-K\"ahler-like. Let $T,A$ and $T^{*},A^{*}$ denote the O'Neill tensors of $\nabla$ and $\nabla^{*}$. The following results hold.
\begin{itemize}
\item The vertical and horizontal distributions are $P$- and $P^{*}$-invariant, and $P$ maps basic fields to basic fields. Every fibre of an almost para-Hermitian-like statistical submersion is an almost para-Hermitian-like manifold with a statistical structure.
\item If $\pi$ is a para-K\"ahler-like statistical submersion, then the base $M'$ and every fibre are para-K\"ahler-like statistical manifolds, and $T_{\hat PU}\hat PV=T_UV$ for vertical $U,V$.
\item If $\mathrm{rank}(\hat P+\hat P^{*})$ equals the fibre dimension, then $A_XY=A^{*}_XY=0$ for horizontal $X,Y$. In particular, if $\hat P=\hat P^{*}$, the horizontal distribution is integrable. This generalizes a theorem for almost para-Hermitian submersions.
\item If the total space is of type para-K\"ahler space form and the rank condition holds, then the base is also of type para-K\"ahler space form. If $\pi$ has isometric fibres, then each fibre is a totally geodesic submanifold of type para-K\"ahler space form, and if both hypotheses hold, then the base and the fibres are flat and $M$ is locally a product of them.
\end{itemize}

\subsection{Inequalities for statistical submanifolds}\label{S10.5}

The theory of statistical submanifolds of para-K\"ahler space forms is more recent. Because the metric is indefinite, one studies spacelike submanifolds, whose induced metric is definite. Decu and Haesen obtained the first Chen-type inequalities for holomorphic and totally real spacelike submanifolds of statistical manifolds of type para-K\"ahler space form. Chen, Decu and V\^ilcu \cite{CDV21} proved optimal inequalities between the normalized scalar curvature and the normalized $\delta$-Casorati curvatures for totally real spacelike submanifolds of such ambient spaces, in the manner of Section~\ref{S6.6}. In the non-statistical setting, Chen had earlier proved optimal inequalities for Lagrangian submanifolds of the flat para-K\"ahler manifold and studied Lagrangian $H$-umbilical submanifolds of para-K\"ahler manifolds. For the definition of Lagrangian $H$-umbilical submanifolds, we refer to \cite{c97,c97.2,c11}.

\section{Statistical submanifolds in Sasakian statistical manifolds}\label{S11}

\subsection{Sasakian and Sasaki-like statistical manifolds}\label{S11.1}

Two different statistical analogues of Sasakian manifolds have been studied. Both start from an almost contact metric manifold $(\widetilde M^{2m+1},\phi,\xi,\eta,\tilde g)$, that is, $\eta(\xi)=1$, $\phi^2=-I+\eta\otimes\xi$, $\phi\xi=0$, $\eta\circ\phi=0$, $\eta(X)=\tilde g(X,\xi)$ and $\tilde g(\phi X,\phi Y)=\tilde g(X,Y)-\eta(X)\eta(Y)$.

\emph{Sasaki-like statistical manifolds} (Takano) are the contact analogue of the K\"ahler-like manifolds of Section~\ref{S9.1}. One adds a tensor field $\phi^{*}$ with $\tilde g(\phi^{*}X,Y)=-\tilde g(X,\phi Y)$, and a statistical structure $(\widetilde\nabla,\tilde g)$ such that
\[
(\widetilde\nabla_X\phi)Y=\tilde g(X,Y)\xi-\eta(Y)X,\qquad \widetilde\nabla_X\xi=-\phi X .
\]

\emph{Sasakian statistical manifolds} (Furuhata, Hasegawa, Okuyama, Sato and Shahid) are statistical manifolds $(\widetilde M,\widetilde\nabla,\tilde g)$ equipped with a Sasakian structure $(\tilde g,\phi,\xi)$ whose Levi-Civita connection satisfies $(\widetilde\nabla^{0}_X\phi)Y=\tilde g(X,Y)\xi-\eta(Y)X$, and whose difference tensor $K_XY=\widetilde\nabla_XY-\widetilde\nabla^{0}_XY$ satisfies $K_X\phi Y+\phi K_XY=0$. They are, in the same sense as in Section~\ref{S8.1}, the contact counterparts of holomorphic statistical manifolds. Real hypersurfaces of holomorphic statistical manifolds admit such structures under a natural curvature condition.

A statistical submanifold $M$ of $\widetilde M$ is \emph{invariant} if $\phi(T_pM)\subset T_pM$, and \emph{anti-invariant} if $\phi(T_pM)\subset T^{\perp}_pM$. In the second case $\xi$ may be tangent or normal to $M$. These notions are the contact analogues of holomorphic and totally real submanifolds of Section~\ref{S8.3}. In each case there is a notion of constant $\phi$-sectional curvature for the ambient manifold, which gives a Sasakian-type statistical space form.

\subsection{Sasaki-like statistical manifolds: Chen-like inequalities}\label{S11.2}

Aytimur and \"Ozg\"ur \cite{AO18} considered statistical submanifolds of Sasaki-like statistical manifolds. They defined invariant and anti-invariant submanifolds, gave examples, and proved two inequalities: a Chen-like inequality which relates the scalar curvature to the squared mean curvatures $\|H\|^2$ and $\|H^{*}\|^2$, and a Chen--Ricci inequality, in each case for these two kinds of submanifolds. The method is that of Section~\ref{S6}: one writes the Gauss equation for the pair $(\nabla,\nabla^{*})$ and estimates the quadratic expression in the second fundamental forms. Aytimur, A.~Mihai and \"Ozg\"ur later continued this work and obtained a Chen first inequality and a Chen inequality for $\delta(2,2)$ for statistical submanifolds of Sasaki-like statistical manifolds, under a curvature condition, in the manner of the K\"ahler-like case of Section~\ref{S9.2}. Alkhaldi, Aquib, Siddiqui and Shahid obtained upper bounds for the normalized $\delta$-Casorati curvatures and the generalized normalized $\delta$-Casorati curvatures of statistical submanifolds of Sasaki-like statistical manifolds of constant curvature, together with a criterion for such a manifold to be $\eta$-Einstein.

\subsection{Chen inequalities in Sasakian statistical manifolds}\label{S11.3}

For Sasakian statistical manifolds of constant curvature, Aquib, Boyom, Alkhaldi and Shahid \cite{Aquib19.2} derived a statistical version of Chen's inequality for statistical submanifolds, and discussed the equality case. It is a statistical analogue of Chen's first inequality in the manner of Sections~\ref{S5} and~\ref{S6}, obtained from the Gauss equation for the pair $(\nabla,\nabla^{*})$, and we do not reproduce its explicit form here.

\subsection{Casorati curvatures in Sasakian statistical manifolds}\label{S11.4}

Aquib, Al-Solamy, Jamali, Aldossary and Boyom \cite{Aquib20} obtained bounds for the normalized $\delta$-Casorati curvatures of statistical submanifolds in Sasakian statistical manifolds with constant curvature, by Oprea's optimization technique. The inequalities are of the type of Theorem~\ref{6.6.th}, with the Casorati curvatures $\mathcal C$, $\mathcal C^{*}$ and the generalized normalized $\delta$-Casorati curvatures of Section~\ref{S6.6}, and the proof is a constrained extremum problem of the same kind as in the proofs of Theorems~\ref{6.6.th} and~\ref{9.4.th}. Lee and Lee had earlier obtained inequalities in terms of Casorati curvatures on Sasakian statistical manifolds.

\section{Statistical submanifolds in Kenmotsu statistical \\manifolds}\label{S12}

\subsection{Kenmotsu statistical manifolds}\label{S12.1}

Let $(\widetilde M^{2m+1},\phi,\xi,\eta,\tilde g)$ be an almost contact metric manifold as in Section~\ref{S11.1}. It is a \emph{Kenmotsu manifold} if its Levi-Civita connection satisfies
\[
(\widetilde\nabla^{0}_X\phi)Y=\tilde g(\phi X,Y)\xi-\eta(Y)\phi X,\qquad \widetilde\nabla^{0}_X\xi=X-\eta(X)\xi .
\]
Kenmotsu manifolds are locally warped products of a K\"ahler manifold and a line. An \emph{almost Kenmotsu} manifold satisfies $d\eta=0$ and $d\Phi=2\eta\wedge\Phi$ for the fundamental form $\Phi$, and is Kenmotsu when it is normal. The statistical analogue was introduced by Furuhata, Hasegawa, Okuyama and Sato: a \emph{Kenmotsu statistical manifold} is a statistical manifold structure on a Kenmotsu manifold which is compatible with the Kenmotsu structure. It is locally the warped product of a holomorphic statistical manifold (Section~\ref{S8.1}) and a line. In particular, Kenmotsu statistical manifolds of constant $\phi$-sectional curvature are constructed from special K\"ahler manifolds.

A Kenmotsu statistical manifold has \emph{constant $\phi$-sectional curvature} $c$ if its statistical curvature tensor $\widetilde S=\frac12(\widetilde R+\widetilde R^{*})$ has the form
\begin{align}\label{12.1.1}
\widetilde S(X,Y)Z={}&\frac{c-3}{4}\{\tilde g(Y,Z)X-\tilde g(X,Z)Y\}\nonumber\\
&+\frac{c+1}{4}\{\tilde g(\phi Y,Z)\phi X-\tilde g(\phi X,Z)\phi Y-2\tilde g(\phi X,Y)\phi Z\nonumber\\
&\qquad-\eta(Y)\eta(Z)X+\eta(X)\eta(Z)Y+\eta(Y)\tilde g(Z,X)\xi-\eta(X)\tilde g(Z,Y)\xi\}.
\end{align}
We write $\widetilde M(c)$ for such a manifold. Decu, Haesen, Verstraelen and V\^ilcu studied curvature invariants of statistical submanifolds of $\widetilde M(c)$, namely inequalities between the scalar curvature and the generalized normalized $\delta$-Casorati curvatures, as in Section~\ref{S6.6}. Siddiqui, Suh and Bahadir proved a Chen--Ricci inequality for such submanifolds by Oprea's optimization method.

\subsection{Chen inequality}\label{S12.2}

Decu and V\^ilcu \cite{Decu25} established a Chen inequality for statistical submanifolds of Kenmotsu statistical manifolds of constant $\phi$-sectional curvature. We do not reproduce its explicit form here, which depends on the position of $\xi$ with respect to $M$ and on the terms in $\phi$ and $\eta$ of \eqref{12.1.1}, and we explain instead how the simplest case follows from the Gauss equation, in the manner of Sections~\ref{S7.2} and~\ref{S9.2}.

A statistical submanifold $M^n$ of $\widetilde M^{2m+1}(c)$ is \emph{anti-invariant} if $\phi(T_pM)\subset T^{\perp}_pM$. If, in addition, $\xi$ is normal to $M$, then for orthonormal tangent vectors $X,Y,Z$ every term of the second bracket in \eqref{12.1.1} vanishes: those with $\tilde g(\phi\cdot,\cdot)$ because $\phi X$ is normal, and those with $\eta$ because $\xi$ is normal. Hence $\tilde g(\widetilde S(X,Y)Y,X)=\frac{c-3}{4}$.

\begin{proposition}\label{12.2.p}
Let $M^n$ be an anti-invariant statistical submanifold of $\widetilde M^{2m+1}(c)$ with $\xi$ normal to $M$. Then for orthonormal $X,Y\in T_pM$,
\[
\tilde g(\widetilde R(X,Y)Y,X)=\tilde g(\widetilde R^{*}(X,Y)Y,X)=\frac{c-3}{4}.
\]
\end{proposition}

As a consequence, the Gauss equations \eqref{6.2.1}--\eqref{6.2.3} hold for $M$ with $a=\frac{c-3}{4}$ and $b=0$, and the Chen-type inequalities of Theorem~\ref{6.5.th} and Theorem~\ref{6.5.th2}, and the Chen--Ricci inequality of Theorem~\ref{6.3.th}, hold for such submanifolds with this value of $a$. For instance, for $n\ge3$ and every plane section $\pi\subset T_pM$,
\[
\tau_0-K_0(\pi)\le\tau-K(\pi)-\frac{(n-2)(n+1)(c-3)}{8}+\frac{n^2(n-2)}{4(n-1)}\big(\|H\|^2+\|H^{*}\|^2\big)+2\big(\widetilde\tau_0-\widetilde K_0(\pi)\big),
\]
with the equality case of Theorem~\ref{6.5.th}. When $\xi$ is tangent to $M$, additional terms in $\eta$ appear, and the details are in \cite{Decu25}.

\subsection{Wintgen inequality for Legendrian submanifolds}\label{S12.3}

G\"or\"un\"u\c{s}, Erken, Yazla and Murathan \cite{Gor19} proved a generalized Wintgen inequality for Legendrian submanifolds of almost Kenmotsu statistical manifolds. A \emph{Legendrian} submanifold of $\widetilde M^{2n+1}$ is an $n$-dimensional integral submanifold of the contact distribution $\ker\eta$, so that $\xi$ is normal and $\phi(T_pM)\subset T^{\perp}_pM$. This is the contact analogue of a Lagrangian submanifold, and the inequality of \cite{Gor19} is the statistical analogue of the Wintgen inequality of Mihai for Legendrian submanifolds of Sasakian space forms. It was motivated by the generalized Wintgen inequality for statistical submanifolds of statistical warped product manifolds, due to Murathan and \c{S}ahin, and by the inequality for statistical manifolds of constant curvature discussed in Section~\ref{S4}. For Legendrian submanifolds the contact terms of the ambient curvature vanish, as in Proposition~\ref{12.2.p}. We refer to \cite{Gor19} for the precise statement.

\section{Statistical submanifolds in cosymplectic statistical \\manifolds}\label{S13}

\subsection{Cosymplectic statistical manifolds}\label{S13.1}

A \emph{cosymplectic manifold} is an almost contact metric manifold $(\widetilde M^{2n+1},\phi,\xi,\eta,\tilde g)$ with $\widetilde\nabla^{0}\phi=0$ (and $\widetilde\nabla^{0}\xi=0$). A \emph{cosymplectic statistical structure} on it is a statistical structure $(\widetilde\nabla,\tilde g)$ with difference tensor $K_XY=\widetilde\nabla_XY-\widetilde\nabla^{0}_XY$ such that $K_X\phi Y+\phi K_XY=0$ \cite{Kazaz24}. A cosymplectic statistical structure has \emph{constant $\phi$-sectional curvature} $c$ if its statistical curvature tensor satisfies
\begin{align}\label{13.1.1}
\widetilde S(X,Y)Z=\frac c4\{&\tilde g(Y,Z)X-\tilde g(X,Z)Y+\tilde g(X,\phi Z)\phi Y-\tilde g(Y,\phi Z)\phi X+2\tilde g(X,\phi Y)\phi Z\nonumber\\
&+\eta(X)\eta(Z)Y-\eta(Y)\eta(Z)X+\tilde g(X,Z)\eta(Y)\xi-\tilde g(Y,Z)\eta(X)\xi\}.
\end{align}
We write $\widetilde M(c)$ for such a manifold. Malek and Akbari obtained bounds for the Casorati curvatures of submanifolds of cosymplectic statistical space forms, and Lone and Lone proved Chen inequalities for statistical submanifolds of cosymplectic statistical manifolds and for Legendrian submanifolds.

\subsection{Euler and Chen inequalities}\label{S13.2}

Kazaz, Aslam and Aquib \cite{Kazaz24} proved an Euler inequality and a Chen inequality for statistical submanifolds of cosymplectic statistical manifolds of constant $\phi$-sectional curvature, with their equality cases, motivated by the problems posed in \cite{Aquib19.2}. Let $M^{m+1}$ be a statistical submanifold of $\widetilde M^{2n+1}(c)$ with $\xi$ tangent to $M$, and let $\{e_1,\dots,e_{m+1}=\xi\}$ be an orthonormal frame of $T_pM$. Put $$\|P\|^2=\sum_{i,j=1}^{m+1}\tilde g(e_i,\phi e_j)^2, \qquad \|h^{0}\|^2=\sum_{i,j}\|h^{0}(e_i,e_j)\|^2,$$ where $h^{0}=\frac12(h+h^{*})$. The scalar curvature $\tau$ is that of $S$, that is, $\tau=\sum_{i<j}K(e_i\wedge e_j)$ with $K(\pi)=\tilde g(S(e_i,e_j)e_j,e_i)$ the sectional curvature of Section~\ref{S6.2}.

\begin{theorem}\cite{Kazaz24}\label{13.2.th}
Let $M$ be a statistical submanifold of a cosymplectic statistical manifold $\widetilde M(c)$, with $\xi$ tangent to $M$. Then
\[
2\tau\ \ge\ \frac c4\big[m(m-1)+3\|P\|^2\big]-\|h^{0}\|^2+(m+1)^2\tilde g(H,H^{*}).
\]
Equality holds if and only if $h=h^{*}$.
\end{theorem}

The proof is a direct computation: by the Gauss equations and \eqref{13.1.1}, $$2\tau=\frac c4[m(m-1)+3\|P\|^2]+(m+1)^2\tilde g(H,H^{*})-\sum_{i,j}\tilde g(h(e_i,e_j),h^{*}(e_i,e_j)),$$ and one uses $\tilde g(h,h^{*})=|h^{0}|^2-\frac14|h-h^{*}|^2$. The same identity is \eqref{6.2.2} with the constant term given by \eqref{13.1.1}. Since $\tilde g(H,H^{*})=\|H\|\|H^{*}\|\cos\theta$, where $\theta$ is the angle between $H$ and $H^{*}$, Theorem~\ref{13.2.th} gives $$2\tau\ge\frac c4[m(m-1)+3\|P\|^2]-\|h^{0}\|^2+(m+1)^2\|H\|\|H^{*}\|\cos\theta.$$ For $\theta=0^{\circ}$ the last term is $(m+1)^2\|H\|\|H^{*}\|$, and for $\theta=90^{\circ}$ it drops \cite{Kazaz24}.

For the Chen inequality, put $\Theta(\pi)=\tilde g(\phi e_1,e_2)^2$ and $\Phi(\pi)=\eta(e_1)^2+\eta(e_2)^2$ for a plane section $\pi=\mathrm{span}\{e_1,e_2\}$.

\begin{theorem}\cite{Kazaz24}\label{13.2.th2}
Let $M^{m+1}$ be a statistical submanifold of a cosymplectic statistical manifold $\widetilde M(c)$, $\xi$ tangent to $M$. Then for every plane section $\pi\subset T_pM$,
\begin{eqnarray*}
\tau-K(\pi)\ \ge && 2\big(\tau_0-K_0(\pi)\big)+\frac c4\Big[(1+m-m^2)-3\|P\|^2+3\Theta(\pi)-\Phi(\pi)\Big]\\
&&-\frac{(m+1)^2(m-1)}{4m}\big(\|H\|^2+\|H^{*}\|^2\big).
\end{eqnarray*}
Equality holds if and only if, for every normal index $\alpha$, $h^{\alpha}_{11}+h^{\alpha}_{22}=h^{\alpha}_{33}=\dots=h^{\alpha}_{m+1\,m+1}$, the same relations hold for $h^{*\alpha}$, and the off-diagonal components satisfy the further conditions stated in \cite{Kazaz24}.
\end{theorem}

The coefficient of $\|H\|^2+\|H^{*}\|^2$ is the one of the Chen first inequality for $n=m+1$. The proof estimates the quadratic form in $h^{\alpha}_{ii}$ by the algebraic lemma of Chen, Mihai and Mihai from Section~\ref{S5}. As in Section~\ref{S6.5}, the terms with $\tau_0$ and $K_0$ appear because the computation compares the Gauss equation for the pair $(\nabla,\nabla^{*})$ with the Gauss equation for $\nabla^{0}$, in which the ambient Levi-Civita curvature has been replaced by the same expression \eqref{13.1.1}. If this is not assumed, then the term $-2(\widetilde\tau_0-\widetilde K_0(\pi))$ of Section~\ref{S6.5} has to be added on the right-hand side.

\begin{corollary}\cite{Kazaz24}
If, at some $p\in M$, there is a plane section $\pi\subset T_pM$ with
\[
\big(\tau-K(\pi)\big)-2\big(\tau_0-K_0(\pi)\big)<\frac c4\Big[(1+m-m^2)-3\|P\|^2+3\Theta(\pi)-\Phi(\pi)\Big],
\]
then $M$ cannot be minimal with respect to $\nabla$ and $\nabla^{*}$ simultaneously.
\end{corollary}

\section{Generic statistical submanifolds}\label{S14}

\subsection{CR-statistical submanifolds and the CR $\delta$-invariant}\label{S14.1}

Recall from Section~\ref{S8.3} that a \emph{CR-statistical submanifold} $M$ of a holomorphic statistical manifold $\widetilde M^{2m}$ carries a holomorphic distribution $D$ with $JD=D$ and a totally real complement $D^{\perp}$ with $JD^{\perp}\subset T^{\perp}M$, equivalently $FP=0$. It is a \emph{generic} statistical submanifold if $D\neq0$ and $JD^{\perp}=T^{\perp}M$ (that is, $f=0$), so that $T^{\perp}M=FD^{\perp}\oplus\mu$, with $\mu=0$ in the case of a real hypersurface $\dim D^{\perp}=1$. For a generic submanifold, $PD=D$, $PD^{\perp}=0$, $FD^{\perp}=T^{\perp}M$ and $t(T^{\perp}M)=D^{\perp}$.

Chen defined the \emph{CR $\delta$-invariant} of a CR-submanifold in a K\"ahler manifold by $\delta(D)(p)=\tau(p)-\tau(D_p)$, the scalar curvature of $M$ minus that of its holomorphic distribution. It was studied by Al-Solamy, Chen and Deshmukh for anti-holomorphic submanifolds in complex space forms, and by Mihai and Presura for generic submanifolds of Sasakian space forms.

Siddiqui, Alkhaldi and Shahid \cite{aliya24} introduced the CR $\delta$-invariant in the statistical setting. For a CR-statistical submanifold, with $\tau^{\nabla,\nabla^{*}}$ the scalar curvature of $S$ as in \eqref{6.2.2},
\[
\delta^{\nabla,\nabla^{*}}(D)(p)=\tau^{\nabla,\nabla^{*}}(p)-\tau^{\nabla,\nabla^{*}}(D_p),
\]
and $\delta^{0}(D)$ denotes the same invariant for the Levi-Civita connection. They studied generic statistical submanifolds of holomorphic statistical manifolds of constant holomorphic sectional curvature $c$, in the sense of \eqref{8.1.2}. They also gave conditions for the integrability of the distributions $D$ and $D^{\perp}$. For a generic submanifold, $D$ is integrable if and only if $F\nabla^{*}_XY=\nabla^{\perp}_XFY$ for all tangent $X,Y$, and $D^{\perp}$ is integrable if the submanifold is totally umbilical with respect to both $\nabla$ and $\nabla^{*}$.

\subsection{Two optimal inequalities}\label{S14.2}

Choose a local orthonormal frame $\{v_1,\dots,v_{2m_1+m_2}\}$ with $v_1,\dots,v_{2m_1}$ tangent to $D$, where $v_{m_1+i}=Jv_i$, and $v_{2m_1+1},\dots,v_{2m_1+m_2}$ tangent to $D^{\perp}$. Define the partial mean curvature vectors $H_D=\frac1{2m_1}\sum_{i=1}^{2m_1}h(v_i,v_i)$ and $H_{D^{\perp}}=\frac1{m_2}\sum_{r}h(v_{2m_1+r},v_{2m_1+r})$, and $H^{*}_D$, $H^{*}_{D^{\perp}}$ for $h^{*}$.

\begin{theorem}\cite{aliya24}\label{14.2.th}
Let $M$ be a generic statistical submanifold of a holomorphic statistical manifold $\widetilde M(c)$ with $\dim D=2m_1$ and $\dim D^{\perp}=m_2$. Then
\begin{eqnarray*}
\delta^{\nabla,\nabla^{*}}(D)\ \ge && 2\delta^{0}(D)+\frac{3m_2^2}{4(m_2+2)}\big(\|H_{D^{\perp}}\|^2+\|H^{*}_{D^{\perp}}\|^2\big)\\
&&-\frac{(2m_1+m_2)^2}{4}\big(\|H\|^2+\|H^{*}\|^2\big)-\frac{c\,m_2}{8}(4m_1+m_2-1).
\end{eqnarray*}
Equality holds if and only if (a) $M$ is $D$-minimal with respect to $\nabla$ and $\nabla^{*}$, (b) $M$ is mixed totally geodesic with respect to $\nabla$ and $\nabla^{*}$, and (c) there is an orthonormal basis $\{v_{2m_1+1},\dots,v_{2m_1+m_2}\}$ of $D^{\perp}$ such that $h^{r}_{rr}=3h^{r}_{ss}$, $h^{*r}_{rr}=3h^{*r}_{ss}$ for $r\neq s$, and $h^{r}_{st}=h^{*r}_{st}=0$ for distinct $r,s,t$.
\end{theorem}

The proof writes $$\delta^{\nabla,\nabla^{*}}(D)=\sum_{i,r}\tilde g(S(v_i,v_r)v_r,v_i)+\frac12\sum_{r,s}\tilde g(S(v_r,v_s)v_s,v_r),$$ uses \eqref{6.2.1} and the identities $2h^{0}=h+h^{*}$ and $4\|h^{0}\|^2=\|h\|^2+\|h^{*}\|^2+2\tilde g(h,h^{*})$, and then the optimization estimate $$\|h_{D^{\perp}}\|^2\ge\frac{3m_2^2}{m_2+2}\|H_{D^{\perp}}\|^2$$ of Chen type for the vectors of $D^{\perp}$. For real hypersurfaces one has $\dim D^{\perp}=1$ and $\delta(D)$ becomes the Ricci curvature $\mathrm{Ric}(JN,JN)$ in the direction $JN$, where $N$ is the unit normal, which gives the following result.

\begin{theorem}\cite{aliya24}\label{14.2.th2}
Let $M$ be a real statistical hypersurface of $\widetilde M(c)$ with $\dim D=2m_1$. Then
\[
\mathrm{Ric}^{\nabla,\nabla^{*}}(JN,JN)\ \ge\ 2\mathrm{Ric}^{0}(JN,JN)-\frac{c\,m_1}{2}-\frac{(2m_1+1)^2}{4}\big(\|H\|^2+\|H^{*}\|^2\big).
\]
Equality holds if and only if $M$ is $D$-minimal with respect to $\nabla$ and $\nabla^{*}$, and there is an orthonormal frame $\{v_1,\dots,v_{2m_1}\}$ of $D$ such that $h(v_i,e)=h^{*}(v_i,e)=0$ and $h(e,e)=h^{*}(e,e)=0$, where $e$ spans $D^{\perp}$.
\end{theorem}

\begin{remark}
In both theorems the constant term arises from the following convention of the proof. The ambient curvature that enters through the Gauss equation of $S$ is the value given by \eqref{8.1.2} on the planes concerned, and the Levi-Civita curvature of the ambient manifold is taken to be given by the same expression. This explains why the term involving $c$ has the opposite sign to the one in the corresponding inequality for $\tau^{\nabla,\nabla^{*}}$ itself, and why $\widetilde K_0$ does not appear, in contrast with Section~\ref{S6}. For a general ambient statistical manifold, terms with the ambient Levi-Civita curvature of the planes concerned must be added, as in Theorem~\ref{6.3.th}.
\end{remark}

\subsection{Generic statistical submersions}\label{S14.3}

The last part of \cite{aliya24} is a submersion version of the same setting. Let $\widetilde M$ be a holomorphic statistical manifold and $M'$ a statistical manifold. A statistical submersion $\pi:\widetilde M\to M'$ (Section~\ref{S10.4}) is a \emph{generic statistical submersion} if $\ker\pi_*=D_1\oplus D_2$ with $JD_1=D_1$ and $D_2$ purely real. For a vertical $X$ write $JX=PX+FX$, with $PX\in D_1$ and $FX$ horizontal, and for horizontal $V$ write $JV=BV+CV$, with $BV\in D_2$ and $CV$ in a $J$-invariant subbundle $\nu$.

\begin{theorem}\cite{aliya24}
Let $\pi:\widetilde M\to M'$ be a generic statistical submersion from a holomorphic statistical manifold. Then $D_1$ is integrable if and only if $\tilde g(T_XJY,FZ)=\tilde g(T_YJX,FZ)$ for all $X,Y\in\Gamma(D_1)$ and $Z\in\Gamma(D_2)$, equivalently with $T$ replaced by $T^{*}$. Moreover, $D_2$ is integrable if and only if $\mathcal V\nabla_VPU-\mathcal V\nabla_UPV+T_VFU-T_UFV\in\Gamma(D_2)$ for all $U,V\in\Gamma(D_2)$, equivalently with $\nabla,T$ replaced by $\nabla^{*},T^{*}$.
\end{theorem}

Here $T$ is the O'Neill tensor of $\nabla$ and $\mathcal V$ the vertical projection. The paper remarks that Theorems~\ref{14.2.th} and~\ref{14.2.th2} can also be studied for generic statistical submersions.

\section{Statistical submanifolds in golden-like statistical \\manifolds}\label{S15}

\subsection{Golden structures and golden-like statistical manifolds}\label{S15.1}

A \emph{golden structure} on a manifold is a $(1,1)$-tensor field $\phi$ with $\phi^2=\phi+I$. It is the analogue of an almost complex or almost product structure, with the polynomial $x^2-x-1$ whose roots are the golden mean $\psi=\frac{1+\sqrt5}2$ and $1-\psi$. If $(M,g)$ is semi-Riemannian and $g(\phi X,Y)=g(X,\phi Y)$, then $(M,g,\phi)$ is a \emph{golden semi-Riemannian manifold}, and
\[
g(\phi X,\phi Y)=g(\phi^2X,Y)=g(\phi X,Y)+g(X,Y).
\]
The structures $\phi$ and $\hat\phi=I-\phi$ occur in pairs. Lone, Bahadir, Park and Hwang \cite{Lone22} introduced the statistical analogue, in the way that Takano introduced K\"ahler-like statistical manifolds. A golden semi-Riemannian manifold $(M,g,\phi)$ with a $(1,1)$-tensor field $\phi^{*}$ satisfying
\begin{equation}\label{15.1.1}
g(\phi X,Y)=g(X,\phi^{*}Y)
\end{equation}
is called a \emph{golden-like statistical manifold}. From \eqref{15.1.1} one obtains $$(\phi^{*})^2=\phi^{*}+I$$ and $$g(\phi X,\phi^{*}Y)=g(\phi X,Y)+g(X,Y).$$ Hence $\phi+\phi^{*}$ and $\phi-\phi^{*}$ are symmetric and skew-symmetric with respect to $g$, respectively, and $(M,g,\phi)$ is golden-like statistical if and only if $(M,g,\phi^{*})$ is. For $\phi=\phi^{*}$ one has a golden semi-Riemannian manifold. In \cite{Lone22} the statistical structure $(\nabla,g)$ and the dual connection $\nabla^{*}$ are those of Section~\ref{S3}, so that the sectional curvature of Opozda, $$K(\pi)=\frac12[g(R(X,Y)Y,X)+g(R^{*}(X,Y)Y,X)-g(R^{0}(X,Y)Y,X)],$$ is the one used.

\begin{example}\cite{Lone22}
On the semi-Euclidean space $\mathbb R^3_1$ with the metric of signature $(-,+,+)$, define $$\phi(x_1,x_2,x_3)=\frac12(x_1+\sqrt5x_2,\ \sqrt5x_1+x_2,\ 2\psi x_3)$$ and $$\phi^{*}(x_1,x_2,x_3)=\frac12(x_1-\sqrt5x_2,\ -\sqrt5x_1+x_2,\ 2\psi x_3).$$ Then $\phi^2=\phi+I$, $(\phi^{*})^2=\phi^{*}+I$ and \eqref{15.1.1} holds, so $(\mathbb R^3_1,g,\phi)$ is a golden-like statistical manifold. The paper gives a family of such examples on $\mathbb R^{2n+m}$.
\end{example}

The natural curvature model is the \emph{golden product space form} $M_p(c_p)\times M_q(c_q)$, with the golden structure induced by the product structure, whose curvature tensor involves $c_p$, $c_q$, the golden mean $\psi$, $\phi$ and the traces $\mathrm{tr}\,\phi$, $\mathrm{tr}\,\phi^2$. The curvature tensor of the dual connection is obtained by replacing $\phi$ with $\phi^{*}$ \cite{Lone22}.

\subsection{Basic inequalities}\label{S15.2}

For a statistical submanifold $M^n$ of a golden-like statistical manifold $\widetilde M^m$, Lone, Bahadir, Park and Hwang \cite{Lone22} obtained two families of inequalities. The first is a Chen-type inequality for $(\tau-K(\pi))-(\tau_0-K_0(\pi))$. It is a lower bound in terms of the squared mean curvatures $\|H\|^2$ and $\|H^{*}\|^2$, of the golden mean $\psi$, of $c_p$, $c_q$, of the traces of $\phi$ and $\phi^2$ restricted to $M$, and of the quantities $\Psi(\pi)=\tilde g(\phi e_1,e_1)\tilde g(\phi e_2,e_2)$ and $\Theta(\pi)=\tilde g(\phi e_1,e_2)\tilde g(\phi^{*}e_1,e_2)$, which measure how far $\pi$ is from being $\phi$-invariant. For a \emph{totally real} submanifold, in the sense that $\phi(T_pM)\subset T^{\perp}_pM$, all the terms in $\phi$ vanish, and the inequality has only the constant terms in $\psi,c_p,c_q$ and the two mean curvature terms. The proof is that of Sections~\ref{S5} and~\ref{S9}: the sectional $K$-curvature is expressed by the Gauss equation for $R$, $R^{*}$ and $R^{0}$, and the algebraic lemma of Chen, Mihai and Mihai bounds the quadratic form.

The second family concerns the generalized normalized $\delta$-Casorati curvatures $\delta_{\mathcal C}(k;n-1)$ and $\hat\delta_{\mathcal C}(k;n-1)$ of Section~\ref{S6.6}, with $$\delta^{0}_{\mathcal C}(k;n-1)=\frac12[\delta_{\mathcal C}(k;n-1)+\delta^{*}_{\mathcal C}(k;n-1)].$$ For $0<k<n(n-1)$ and for $k>n(n-1)$ the authors prove an upper bound of the normalized scalar curvature $\rho$ by $\delta^{0}_{\mathcal C}(k;n-1)$ and by a term in $g(H,H^{*})$ and $\|H^{0}\|^2$, plus a constant depending on $\psi$, $c_p$, $c_q$ and on the traces of $\phi$ and $\phi^2$ on $TM$. There is a corollary for totally real submanifolds. The normalized $\delta$-Casorati curvatures $\delta_{\mathcal C}(n-1)$, $\hat\delta_{\mathcal C}(n-1)$ are obtained by taking $k=\frac{n(n-1)}2$, by the relations in Section~\ref{S6.6}. The proof uses Oprea's optimization method, as for Theorem~\ref{6.6.th}: the difference of the two sides is a quadratic form $\mathcal P$ in the components $h^{0\alpha}_{ii}$ of $h^{0}=\frac12(h+h^{*})$, which is minimized under the linear constraint $\sum_ih^{0\alpha}_{ii}=\mathrm{const}$.

\subsection{Casorati ideal submanifolds}\label{S15.3}

A submanifold for which equality holds in the above Casorati inequalities at every point is a \emph{Casorati ideal} submanifold. The equality analysis is simple here. The critical point of the quadratic form $\mathcal P$ forces $h^{0}_{ij}=0$ for all $i,j$ and all normal directions, so equality holds at $p$ if and only if $h+h^{*}=0$ at $p$.

\begin{theorem}\cite{Lone22}\label{15.3.th}
The Casorati ideal Lagrangian submanifolds, that is, the Lagrangian submanifolds attaining equality in the Casorati inequalities of the previous subsection, are totally geodesic with respect to the Levi-Civita connection.
\end{theorem}

In the same circle of ideas, later papers considered Norden golden-like and metallic-like statistical manifolds and golden-like statistical manifolds with a semi-symmetric metric connection, obtaining Chen-type and Casorati inequalities in the manner of this section.

\section{Submanifolds in statistical warped product manifolds}\label{S16}

\subsection{Statistical warped product manifolds}\label{S16.1}

Let $(N_1,g_1)$ and $(N_2,g_2)$ be (pseudo-)Riemannian manifolds and $f>0$ a smooth function on $N_1$. The warped product $\widetilde N=N_1\times_fN_2$ is the product manifold with the metric
\[
\tilde g(E,F)=g_1(\pi_*E,\pi_*F)+f^2(u)\,g_2(\pi'_*E,\pi'_*F),
\]
where $\pi,\pi'$ are the projections onto $N_1$ and $N_2$. Warped products are used in relativity because many space-time models, in particular the generalized Robertson--Walker space-times of Section~\ref{S16.6}, are warped products. For a vector field $X$ on $N_1$ and $U$ on $N_2$ we use the same letters for their lifts, and write $\mathrm{Hess}_f$ for the Hessian of $f$.

Todjihounde constructed dualistic structures on warped products, in the form presented in \cite{aliya19.2}. If $(g_1,\nabla^{N_1},\nabla^{N_1*})$ and $(g_2,\nabla^{N_2},\nabla^{N_2*})$ are dualistic structures on $N_1$ and $N_2$, then the following connections $D,D^{*}$ on $N_1\times N_2$ give a dualistic structure $(\tilde g,D,D^{*})$:
\begin{align}\label{16.1.1}
D_XY&=\nabla^{N_1}_XY, & D_XU&=D_UX=\frac{Xf}{f}\,U, & D_UV&=\nabla^{N_2}_UV-\frac{\tilde g(U,V)}{f}\,\mathrm{grad}\,f,
\end{align}
and $D^{*}$ is given by the same formulas with $\nabla^{N_1*},\nabla^{N_2*}$. Both $D$ and $D^{*}$ project to $\nabla^{N_1},\nabla^{N_1*}$ on $N_1$ and to $\nabla^{N_2},\nabla^{N_2*}$ on the fibres. A \emph{statistical warped product manifold} is such a triple. The curvature of $D$ is determined by $R_1,R_2$ and $f$ \cite{aliya19.2}:

\begin{lemma}\cite{aliya19.2}\label{16.1.l}
For $X,Y,Z$ tangent to $N_1$ and $U,V,W$ tangent to $N_2$, the curvature tensor $\widetilde R$ of $D$ satisfies
\begin{enumerate}[label=\textup{(\alph*)}]
\item $\widetilde R(X,Y)Z=R_1(X,Y)Z$;
\item $\widetilde R(U,Y)Z=-f^{-1}\,\mathrm{Hess}_f(Y,Z)\,U$;
\item $\widetilde R(X,Y)W=0$ and $\widetilde R(U,V)Z=0$;
\item $\widetilde R(X,V)W=-f^{-1}\tilde g(V,W)\,D_X(\mathrm{grad}\,f)$.
\end{enumerate}
The component $\widetilde R(U,V)W$ is the sum of $R_2(U,V)W$ and a term in $\|\mathrm{grad}\,f\|^2$. The same holds for $\widetilde R^{*}$ with $D^{*}$ and the dual data.
\end{lemma}

By \eqref{16.1.1}, the Levi-Civita connection of $\tilde g$ is the average $\frac12(D+D^{*})$ and agrees with the usual warped product Levi-Civita connection. A statistical warped product manifold of the form $\mathbb R\times_fN$ is called a \emph{statistical warped product manifold with a line base}, and these are the ones to which the inequalities below apply.

\begin{remark}
Lemma~\ref{16.1.l} shows that the statistical sectional curvature $\widetilde K=\tilde g(\widetilde S(E,F)F,E)$ of a plane spanned by a base direction and a fibre direction is $-f^{-1}\mathrm{Hess}_f(X,X)$, with the Hessian taken with respect to $\nabla^{N_1}$ for $\widetilde R$ and $\nabla^{N_1*}$ for $\widetilde R^{*}$, and that the planes tangent to the base or to the fibre involve only $R_1$ or $R_2$ and $\|\mathrm{grad}\,f\|^2$. This is why the Hessian and the Laplacian of $f$ enter every inequality below, in place of the constant of Sections~\ref{S4}--\ref{S6}.
\end{remark}

\subsection{Wintgen-like inequality}\label{S16.2}

Murathan and \c{S}ahin \cite{Mur18} began the study of statistical submanifolds of statistical warped product manifolds. They constructed two new examples of statistical warped products, and provided a method to construct Kenmotsu-like and cosymplectic-like statistical manifolds from a K\"ahler-like statistical manifold, extending the construction of Furuhata, Hasegawa, Okuyama and Sato for Kenmotsu statistical manifolds (Section~\ref{S12.1}). Their main result is a generalized Wintgen inequality for statistical submanifolds of statistical warped product manifolds, in the manner of the inequality for statistical manifolds of constant curvature of Section~\ref{S4}. In the warped product case, the ambient curvature on the tangent planes is given by Lemma~\ref{16.1.l}, so the constant-curvature terms of Section~\ref{S4} are replaced by terms involving $\mathrm{Hess}_f$. For Legendrian submanifolds of almost Kenmotsu statistical manifolds, see also Section~\ref{S12.3}.

\subsection{Chen's first inequality}\label{S16.3}

Al-Solamy, Bansal, Chen, Murathan and Shahid \cite{Al20} derived Chen inequalities for statistical submanifolds of statistical warped product manifolds $\mathbb R\times_fM$, and a Chen inequality for Legendrian statistical submanifolds of such manifolds. They gave applications to a statistical warped product manifold which is equivalent to a hyperbolic space, and constructed new examples.

Siddiqui, Murathan and Siddiqi \cite{aliya21} studied statistical submanifolds of statistical warped products with several examples. They proved Chen's first inequality for such submanifolds and discussed its equality case. They also studied statistical warped product immersions. The inequality is a statistical analogue of Chen's first inequality, of the type of Theorem~\ref{6.5.th}, and we refer to \cite{aliya21} for the precise statement and the equality conditions.

\subsection{Statistical solitons and warped product submanifolds}\label{S16.4}

Siddiqui, Chen and Bahadir \cite{aliya19.2} investigated two questions. First, they defined \emph{statistical solitons}, the statistical analogue of Ricci solitons, on Ricci-symmetric statistical warped products $\mathbb R\times_fN_2$ and $N_1\times_f\mathbb R$. They studied the conditions under which the base manifold or the fibre of a statistical warped product is a statistical soliton. Second, they considered statistical warped products immersed as submanifolds in a statistical manifold of constant curvature. For these they proved a Chen inequality that involves the scalar curvature, the squared mean curvature, and the Laplacian $\Delta f$ of the warping function with respect to the Levi-Civita connection. This is the statistical version of Chen's classical inequality for warped product submanifolds of real space forms, which bounds $\Delta f/f$ by the squared mean curvature and the curvature of the ambient space. The paper also establishes a relationship between the scalar curvature and the Casorati curvatures in terms of $\Delta f$, in the manner of Section~\ref{S6.6}, for statistical warped product submanifolds in the same ambient space, and it provides two examples of such submanifolds.

\subsection{The Euler inequality}\label{S16.5}

The Euler inequality of Sections~\ref{S5.3} and~\ref{S13.2} has the following general form, which follows from \eqref{6.2.2} and the identity $\tilde g(h,h^{*})=\|h^{0}\|^2-\frac14\|h-h^{*}\|^2$: for a statistical submanifold $M^n$ of a statistical manifold of quasi-constant curvature,
\begin{equation}\label{16.5.1}
2\tau^{\nabla,\nabla^{*}}\ \ge\ n(n-1)a+2(n-1)b\|P^{T}\|^2-\|h^{0}\|^2+n^2\tilde g(H,H^{*}),
\end{equation}
with equality if and only if $h=h^{*}$. Satoh, Furuhata, Hasegawa, Nakane, Okuyama, Sato, Shahid and Siddiqui \cite{Satoh21} generalized the Euler inequality for statistical submanifolds. They described several basic examples of \emph{doubly autoparallel} statistical submanifolds, that is, submanifolds with $h=h^{*}=0$, in warped product spaces, for which equality holds at every point, and they also gave examples of doubly totally umbilical submanifolds. Doubly autoparallel submanifolds attain equality in \eqref{16.5.1} because $h=h^{*}=0$ implies $h=h^{*}$.

\subsection{Statistical spacelike hypersurfaces of GRW spacetimes}\label{S16.6}

A \emph{generalized Robertson--Walker} (GRW) spacetime is a Lorentzian warped product $\widetilde M=I\times_fF$ with metric $-dt^2+f^2(t)g_F$, where $I\subset\mathbb R$ is an interval and $(F,g_F)$ is a Riemannian manifold, the fibre. It extends the Robertson--Walker models, in which $F$ is three-dimensional with constant sectional curvature. Singha, Ciobanu, Kumar, Mihai, Aydin and Rani \cite{Singh25} studied GRW spacetimes whose fibre is a statistical manifold. By the construction of Section~\ref{S16.1}, this gives a statistical structure on the GRW spacetime. They then studied statistical spacelike hypersurfaces of such spacetimes, and gave necessary and sufficient conditions for a statistical spacelike hypersurface to be a statistical Ricci soliton. They also examined the case in which both the fibre and the GRW spacetime are Ricci solitons, and determined the conditions under which the statistical spacelike hypersurface is a statistical Ricci soliton. This is related to the statistical solitons of Section~\ref{S16.4}.

\section{Statistical submanifolds and $\delta$-invariants}\label{S17}

\subsection{A new sectional curvature for statistical manifolds}\label{S17.1}

Furuhata, Hasegawa and Satoh \cite{FHS22} defined $\delta$-invariants for statistical manifolds by means of a new sectional curvature, different from Opozda's curvature of Section~\ref{S3.1} and from the curvature given by the tensor $[K,K]$, and they obtained a Chen inequality for statistical submanifolds. This framework contains the Hessian results of Section~\ref{S5} as special cases, and we recall it here.

Let $(\nabla,g)$ be a statistical structure on $M$, $\nabla^{0}$ the Levi-Civita connection of $g$, and $K_XY=\nabla_XY-\nabla^{0}_XY=\frac12(\nabla-\nabla^{*})_XY$, as in Section~\ref{S3}. Then $K_XY=K_YX$ and $g(K_XY,Z)=g(Y,K_XZ)$. Let $S=\frac12(R+R^{*})$ be the statistical curvature tensor, and $K^{S}(e_i\wedge e_j)=g(S(e_i,e_j)e_j,e_i)$ the statistical sectional curvature of Opozda, written $K$ in Section~\ref{S3.1}. One has
\[
S(X,Y)Z=R^{0}(X,Y)Z+[K_X,K_Y]Z .
\]
The \emph{$U$-curvature tensor} is defined by
\begin{equation}\label{17.1.1}
U(X,Y)Z=R^{0}(X,Y)Z-[K_X,K_Y]Z=2R^{0}(X,Y)Z-S(X,Y)Z,
\end{equation}
and the \emph{$U$ sectional curvature} of a plane $e_i\wedge e_j$ is $$K^{U}(e_i\wedge e_j)=g(U(e_i,e_j)e_j,e_i)=2K_0(e_i\wedge e_j)-K^{S}(e_i\wedge e_j).$$ It is well defined on planes because $K^{S}$ is. The \emph{$U$ scalar curvature} is $$\rho^{U}=2\sum_{i<j}K^{U}(e_i\wedge e_j)=2\rho^{0}-\rho,$$ where $\rho=2\sum_{i<j}K^{S}(e_i\wedge e_j)$ is the statistical scalar curvature and $\rho^{0}$ the scalar curvature of $g$. If $K=0$, that is, $\nabla=\nabla^{0}$, then $U=R^{0}$ and $K^{U}$ is the Riemannian sectional curvature. In terms of the Hessian-type curvature \eqref{5.2.2} of Section~\ref{S5.2} one has $K^{U}=K_0-K$.

For a Hessian manifold of constant Hessian curvature $c$, we have $R=R^{*}=0$ and $S=0$, so that $U=2R^{0}$ and the $U$ sectional curvature is the constant $-c/2$, since the Levi-Civita curvature is $-c/4$ by \eqref{5.1.2}. Thus statistical manifolds of constant $U$ sectional curvature contain the manifolds $\widetilde M^m(c)$ of Section~\ref{S5.1}. The converse is false, as the examples in Section~\ref{S17.5} show.

\subsection{The $\delta$-invariants for $U$ sectional curvatures}\label{S17.2}

Let $n\ge3$, $k\ge1$ and let $S(n,k)$ be the set of unordered $k$-tuples $(n_1,\dots,n_k)$ of integers with $2\le n_q<n$ and $n_1+\dots+n_k\le n$, as in Section~\ref{S5.6}. For a subspace $L\subset T_xM$ with orthonormal basis $\{e_1,\dots,e_l\}$ put $\rho^{U}(L)=2\sum_{1\le i<j\le l}K^{U}(e_i\wedge e_j)$. The \emph{$\delta$-invariant of $(\nabla,g)$ for $U$ of type $(n_1,\dots,n_k)$} is
\begin{equation}\label{17.2.1}
\delta^{U}(n_1,\dots,n_k)(x)=\frac12\Big[\rho^{U}(x)-\inf\Big\{\sum_{q=1}^{k}\rho^{U}(L_q)\Big\}\Big],
\end{equation}
where $L_1,\dots,L_k$ run over all mutually orthogonal subspaces of $T_xM$ with $\dim L_q=n_q$, and $\delta^{U}(\emptyset)=\rho^{U}/2$. The factor $\frac12$ is there because Chen's scalar curvature is half the one used here. For $(M,\nabla^{0},g)$, the invariant $\delta^{U}(n_1,\dots,n_k)$ is Chen's invariant $\delta(n_1,\dots,n_k)$. One can define other $\delta$-invariants from $K^{S}$ or from $[K,K]$, but $\delta^{U}$ is the right one for relating the invariant to the sum $\|H\|^2+\|H^{*}\|^2$ of the squared mean curvatures. We use the constants
\begin{equation}\label{17.2.2}
b(n_1,\dots,n_k)=\frac12\Big[n(n-1)-\sum_{q=1}^{k}n_q(n_q-1)\Big],\qquad
c(n_1,\dots,n_k)=\frac{n^2}{2}\cdot\frac{n+k-\sum_qn_q-1}{n+k-\sum_qn_q},
\end{equation}
and $b(\emptyset)=c(\emptyset)=\frac12n(n-1)$, which are the constants of Chen's general inequality.

\subsection{The Chen inequality}\label{S17.3}

The proof rests on an algebraic lemma, a refinement of Section~\ref{S5.6}. Put $l_0=0$ and $l_q=n_1+\dots+n_q$.

\begin{lemma}\cite{FHS22}\label{17.3.l}
Let $(n_1,\dots,n_k)\in S(n,k)$ with $n\ge l_k+1$, and let $a_1,\dots,a_n\in\mathbb R$. Then
\[
(n+k-l_k-1)\Big(\sum_{i=1}^{n}a_i\Big)^2\ \ge\ 2(n+k-l_k)\Big(\sum_{1\le i<j\le n}a_ia_j-\sum_{q=1}^{k}\ \sum_{l_{q-1}<i<j\le l_q}a_ia_j\Big),
\]
with equality if and only if $A_1=\dots=A_k=a_{l_k+1}=\dots=a_n$, where $A_q=a_{l_{q-1}+1}+\dots+a_{l_q}$. For $k=0$ the corresponding statement is $(n-1)(\sum a_i)^2\ge2n\sum_{i<j}a_ia_j$, with equality if and only if all $a_i$ are equal.
\end{lemma}

The lemma follows from an identity which expresses the difference of the two sides as a sum of squares, namely $\sum_{l_k<i<j\le n}(a_i-a_j)^2+\sum_{q}\sum_{i>l_k}(A_q-a_i)^2+\sum_{q<r}(A_q-A_r)^2$. This is simpler than the proof of the Riemannian lemma.

Let $M^n$ be a statistical submanifold of $\widetilde M^{n+p}$ with second fundamental forms $h,h^{*}$ and mean curvature vectors $H,H^{*}$ as in Section~\ref{S5.2}. The submanifold is \emph{doubly totally geodesic} (also called \emph{doubly autoparallel}) if $h=h^{*}=0$, \emph{doubly totally umbilical} if $h=g\otimes H$ and $h^{*}=g\otimes H^{*}$, and \emph{doubly minimal} if $H=H^{*}=0$. A doubly minimal statistical immersion is an isometric minimal immersion of $(M,g)$ into $(\widetilde M,\tilde g)$. The Gauss equations for $R$, $S$ and $R^{0}$ give for orthonormal $e_i,e_j$
\[
K^{U}(e_i\wedge e_j)=\widetilde K^{U}(e_i\wedge e_j)+\frac12\sum_{\alpha}\Big[h^{\alpha}_{ii}h^{\alpha}_{jj}+h^{*\alpha}_{ii}h^{*\alpha}_{jj}-(h^{\alpha}_{ij})^2-(h^{*\alpha}_{ij})^2\Big],
\]
which is \eqref{5.2.3} in the notation of this section.

\begin{proposition}\cite{FHS22}\label{17.3.p}
Let $M^n$ $(n\ge2)$ be a statistical submanifold of a statistical manifold $\widetilde M^{n+p}$. Then
\[
\delta^{U}(\emptyset)\ \le\ b(\emptyset)\max\widetilde K^{U}+c(\emptyset)\,\frac{\|H\|^2+\|H^{*}\|^2}{2},
\]
where $\max\widetilde K^{U}$ is the maximum of $\widetilde K^{U}$ over the plane sections of $TM$. If $\widetilde M$ has constant $U$ sectional curvature, then equality holds at $x$ if and only if $h_x=g_x\otimes H_x$ and $h^{*}_x=g_x\otimes H^{*}_x$.
\end{proposition}

\begin{theorem}\cite{FHS22}\label{17.3.th}
Let $M^n$ $(n\ge3)$ be a statistical submanifold of a statistical manifold $\widetilde M^{n+p}$, and let $(n_1,\dots,n_k)\in S(n,k)$. Then
\begin{equation}\label{17.3.1}
\delta^{U}(n_1,\dots,n_k)\ \le\ b(n_1,\dots,n_k)\max\widetilde K^{U}+c(n_1,\dots,n_k)\,\frac{\|H\|^2+\|H^{*}\|^2}{2},
\end{equation}
where $\max\widetilde K^{U}$ is as above. If $\widetilde M$ is of constant $U$ sectional curvature, then equality holds at $x\in M$ if and only if there exist mutually orthogonal subspaces $L_1,\dots,L_k\subset T_xM$ with $\dim L_q=n_q$ and an adapted orthonormal basis, with $L_q=\mathrm{span}\{e_{l_{q-1}+1},\dots,e_{l_q}\}$, such that for every $\alpha$
\begin{align*}
\sum_{i=1}^{l_1}h^{\alpha}_{ii}=\dots=\sum_{i=l_{k-1}+1}^{l_k}h^{\alpha}_{ii}&=h^{\alpha}_{l_k+1\,l_k+1}=\dots=h^{\alpha}_{nn},\\
\sum_{i=1}^{l_1}h^{*\alpha}_{ii}=\dots=\sum_{i=l_{k-1}+1}^{l_k}h^{*\alpha}_{ii}&=h^{*\alpha}_{l_k+1\,l_k+1}=\dots=h^{*\alpha}_{nn},
\end{align*}
and $h^{\alpha}_{ij}=h^{*\alpha}_{ij}=0$ whenever $i\le l_q<l_q+1\le j$ for some $q$, or $l_k+1\le i<j\le n$.
\end{theorem}

The off-diagonal condition says that $h$ and $h^{*}$ vanish on pairs of basis vectors which do not lie in the same block $L_q$, and on pairs from the last group of $n-l_k$ vectors; the components inside each block are unrestricted. This agrees with the equality conditions of Theorems~\ref{5.4.th}, \ref{5.5.th} and \ref{5.6.th}. The proof of Theorem~\ref{17.3.th} subtracts the Gauss equation for the planes inside the blocks from that of the whole of $T_xM$, drops the terms $-(h^{\alpha}_{ij})^2-(h^{*\alpha}_{ij})^2\le0$ for the planes in the blocks, and then applies Lemma~\ref{17.3.l} with $a_i=h^{\alpha}_{ii}$ and with $a_i=h^{*\alpha}_{ii}$.

\subsection{Corollaries}\label{S17.4}

\begin{corollary}\cite{FHS22}
If $\widetilde\nabla=\widetilde\nabla^{0}$, then $K=0$, $H=H^{*}=\widehat H$ and $\widetilde K^{U}=\tilde c$ for an ambient manifold of constant curvature $\tilde c$, and \eqref{17.3.1} becomes Chen's general inequality for Riemannian submanifolds,
\[
\delta(n_1,\dots,n_k)\le b(n_1,\dots,n_k)\,\tilde c+c(n_1,\dots,n_k)\|\widehat H\|^2 .
\]
\end{corollary}

\begin{corollary}\cite{FHS22}\label{17.4.c}
Let $\widetilde M^{n+p}$ be a Hessian manifold of constant Hessian curvature $\kappa$. Then for every statistical submanifold $M^n$ and $(n_1,\dots,n_k)\in S(n,k)$,
\[
\delta^{U}(n_1,\dots,n_k)\ \le\ -\frac{\kappa}{2}\,b(n_1,\dots,n_k)+c(n_1,\dots,n_k)\,\frac{\|H\|^2+\|H^{*}\|^2}{2}.
\]
\end{corollary}

In the Hessian case $\widetilde K^{U}=-\kappa/2$. By $K^{U}=K_0-K$ and \eqref{17.2.2}, Corollary~\ref{17.4.c} is exactly the inequality of Theorem~\ref{5.6.th}, with $c=\kappa$, written in terms of $\delta^{U}$. The case $k=1$, $n_1=2$ is the Chen first inequality of Theorem~\ref{5.4.th}, and $k=2$, $n_1=n_2=2$ is the $\delta(2,2)$ inequality of A.~Mihai and I.~Mihai in Theorem~\ref{5.5.th}. In particular, \cite{FHS22} reformulates and generalizes the $\delta(2,2)$ inequality, whose authors had not defined a $\delta$-invariant for a statistical manifold.

\subsection{Examples and non-existence results}\label{S17.5}

The following examples are given in \cite{FHS22}.
\begin{enumerate}[label=\textup{(\arabic*)}]
\item $\widetilde M=(\mathbb R_{+})^n$ with $\tilde g=\sum_i(dy^i)^2$ and $\widetilde\nabla_{\partial_j}\partial_i=-\delta_{ij}(y^i)^{-1}\partial_i$ is a Hessian manifold of constant Hessian curvature $0$ whose $U$ sectional curvature vanishes, so $\delta^{\widetilde U}(n_1,\dots,n_k)=0$.
\item For $\alpha\in\mathbb R$, let $\mathbb H^n=\{y_n>0\}$ with $\tilde g=(y^n)^{-2}\sum_A(dy^A)^2$ and $\widetilde\nabla^{(\alpha)}=\widetilde\nabla^{0}+\alpha\widetilde K$ for an explicit tensor $\widetilde K$ with $[\widetilde K,\widetilde K](X,Y)Z=\tilde g(Y,Z)X-\tilde g(X,Z)Y$. Then $\widetilde U=-(1+\alpha^2)\{\tilde g(Y,Z)X-\tilde g(X,Z)Y\}$, so the $U$ sectional curvature is the constant $-(1+\alpha^2)$ and $\delta^{\widetilde U}(n_1,\dots,n_k)=-b(n_1,\dots,n_k)(1+\alpha^2)$. For $\alpha=1$ this is a Hessian manifold of constant Hessian curvature $4$, in agreement with $-\kappa/2=-2$.
\item Let $S^{2n+1}$ be the unit sphere with its standard Sasakian structure $(g,\phi,\xi)$, and $K(X,Y)=g(X,\xi)g(Y,\xi)\xi$. Then $\nabla=\nabla^{0}+K$ is a statistical structure of constant $U$ sectional curvature $1$, since $U=R^{0}$, and $\delta^{U}(n_1,\dots,n_k)=b(n_1,\dots,n_k)$.
\end{enumerate}
Inclusions in the manifold of example (2) show that equality can hold. The inclusion $\mathbb H^m\to\mathbb H^n$ at constant values of the last $p$ coordinates is doubly totally geodesic, with $\delta^{U}(n_1,\dots,n_k)=-b(1+\alpha^2)$ equal to the right-hand side of \eqref{17.3.1}. The inclusion $\mathbb R^m\to\mathbb H^n$ as a horosphere is doubly totally umbilical with $h=(1+\alpha)a_p\,g\otimes\partial_{y^n}$ and $h^{*}=(1-\alpha)a_p\,g\otimes\partial_{y^n}$, and it attains equality in Proposition~\ref{17.3.p}, but not in \eqref{17.3.1} when $k\ge1$, since $c-b>0$ in that case \cite{FHS22}.

As an application of Proposition~\ref{17.3.p} and Theorem~\ref{17.3.th} one obtains a non-existence result.

\begin{corollary}\cite{FHS22}
Let $\widetilde M$ be a statistical manifold of non-positive $U$ sectional curvature. If, at some point $x$ of a statistical manifold $M^n$, there are $k\ge0$ and $(n_1,\dots,n_k)\in S(n,k)$ with $\delta^{U}(n_1,\dots,n_k)(x)>0$, then $M$ admits no doubly minimal statistical immersion into $\widetilde M$, in any codimension. This applies to the manifolds of examples \textup{(1)} and \textup{(2)}.
\end{corollary}

\end{document}